\documentclass[11pt,letterpaper]{article}

\usepackage[margin=1in]{geometry}
\usepackage{amsmath,amssymb,amsfonts,amsthm}
\usepackage{graphicx,tikz,microtype}
\usepackage[authoryear,round]{natbib}
\usepackage[hidelinks]{hyperref}
\hypersetup{
  pdftitle={Information Loss in Bayesian Decision Problems: A Partial-Matching Perspective},
  pdfauthor={Rami V. Tabri}
}
\numberwithin{equation}{section}
\newtheorem{theorem}{Theorem}
\newtheorem{proposition}{Proposition}
\newtheorem{corollary}{Corollary}
\newcommand{\X}{\mathcal X}
\newcommand{\Y}{\mathcal Y}
\newcommand{\Z}{\mathcal Z}
\newcommand{\Ac}{\mathsf A}
\newcommand{\M}{\mathcal M}
\newcommand{\EE}{\mathbb E}
\newcommand{\one}{\mathbf 1}
\newcommand{\dd}{\,\mathrm d}
\newcommand{\calE}{\mathcal E}
\newcommand{\calF}{\mathcal F}
\newcommand{\TV}{\mathrm{TV}}

\title{Information Loss in Bayesian Decision Problems:\\ A Partial-Matching Perspective}
\author{Rami V. Tabri\\[0.4em]
\small Department of Econometrics and Business Statistics, Monash University\\
\small Melbourne, Australia\\
\small \texttt{rami.tabri@monash.edu}}
\date{December 2026}

\begin{document}
\maketitle

\begin{abstract}
Processing observations can make previously avoidable losses
unavoidable. Which distinctions between original observations
matter for recovering lost information? I approach this question
through partial optimal transport. Each action's residual loss
measure weights the distribution of original observations by
the additional conditional expected loss from choosing that
action instead of an optimal one. The increase in minimum Bayes
risk equals the common mass that processing creates among these
measures. The matched mass is determined, but contributions
from original observations may vary. I derive sharp bounds on
these contributions. Retaining a statistic reduces minimum
Bayes risk by the smallest mass, across optimal matching plans,
assigned to matches among original observations that the
statistic distinguishes. A binary statistic recovers all lost
decision-relevant information in a Gaussian classification
example without reconstructing the discarded variable. An
inventory example shows that equal increases in minimum expected
cost need not imply equal values of retaining additional
statistics.
\end{abstract}

\noindent\textbf{Keywords:} Bayesian decision theory; Statistical information;
Partial optimal transport; Data reduction; Sharp bounds.

\section{Introduction}\label{sec:intro}

Statistical decisions are often based on a processed version of the information originally available. A sample may be replaced by a collection of summary statistics, a continuous measurement may be grouped into intervals, or an observation may be imperfectly recorded. Not all information lost through processing is relevant to the decision problem at hand. A statistic, for example, need not be sufficient for an experiment to preserve the minimum Bayes risk in a given decision problem. This distinction is important both when deciding which information to retain and when assessing the consequences of losing information through an imperfect reporting mechanism.

The distinction has its foundations in the comparison of statistical experiments \citep{blackwell1951,blackwell1953} and the decision-theoretic measurement of statistical information \citep{lindley1956,degroot1962}. When information is valued through reductions in minimum Bayes risk, the loss of information under processing is measured by the increase in this risk. Representations of this quantity through generalized entropies, divergences and posterior regrets connect the comparison of experiments to convexity \citep{goeldegroot1979,reidwilliamson2011,vanrooyenwilliamson2015,duchietal2018}. More recently, \citet{williamsoncranko2024} develop a geometric representation of statistical information through support functions of convex sets associated with loss functions. However, the increase in minimum Bayes risk measures the magnitude of decision-relevant information loss without, in itself, revealing its underlying structure. This raises the following question: can the increase in minimum Bayes risk be represented in a way that reveals how processing makes previously avoidable losses unavoidable and allows one to investigate the origins of these losses?

I address this question by distinguishing two components of the conditional expected losses associated with the available actions. At each original observation, the smallest of these losses is a common component incurred regardless of which action is selected. The remaining losses, which I refer to as residual losses, measure the additional conditional expected loss from selecting an action instead of an optimal one. Because at least one action has zero residual loss at each observation, there is no positive residual loss common to all actions at the same observation. Processing can change this property. Although residual losses associated with different actions may originate at distinct observations, processing can make those observations compatible with a common report. If the report no longer permits the selection of an action that is optimal at almost every compatible original observation, some residual loss becomes unavoidable regardless of which action is selected. This suggests measuring the unavoidable loss by the amount of residual loss that processing makes common to all actions.

I formalize this idea through partial optimal transport. Each action determines a finite loss measure on the observation space. Their greatest common submeasure represents the maximal mass that can be matched at identical observations and its total mass equals minimum Bayes risk. Removing this common component leaves residual loss measures with no simultaneous common mass. Processing can create common mass among their images, and the amount newly matched equals the increase in minimum Bayes risk. A lifted partial transport problem describes the original observations supplying this mass at common reports; its normalized dual recovers a Bayes rule based on the report.

The allocation of the newly matched mass across original observations need not be unique. I characterize all optimal plans and show that, for any finite measurable partitions of the original observation space, their allocations across regions admit an exact conditional polytope representation. This representation yields sharp bounds on functions of the regions from which matched mass originates, including explicit marginal and joint bounds. The original sources of regret for a specified reported-data Bayes rule are determined, whereas simultaneous residual contributions from alternative actions may vary across optimal plans.

Why is the structure of these matches of statistical interest? Suppose an additional statistic of the original observation can be retained alongside a processed observation. I show that the reduction in minimum Bayes risk obtained by retaining this statistic equals the smallest mass, over all optimal residual matching plans, assigned to tuples of original observations that the statistic distinguishes. A corresponding measure identity locates the gain over reports. This connects sharp source-profile bounds to the decision-relevant informational content of statistical summaries. The result applies also to statistics with general standard Borel ranges. In particular, it characterizes when an additional statistic leaves no residual information loss, or has no value for the specified decision problem.

The structure of the original optimal actions further constrains the geometry. A simultaneous residual match cannot have a common original optimal action, but pairwise compatibility need not imply joint compatibility when optimal actions are not unique. For ordered convex decisions, I show that the loss measure decomposes into binary matches at successive action thresholds. These results explain how properties of the loss function determine the structure of information loss. A Gaussian classification example illustrates the localization of the loss from discarding a variable, the sharp bounds on its sources, and the recovery of decision-relevant information through a binary statistic. An ordered inventory example illustrates a different way in which information loss of identical magnitude can have different statistical consequences.

\subsection{Relation to the literature}
The scalar quantity represented here is the loss of decision-specific statistical information in the sense of \citet{degroot1962}. Its connections with generalized entropies and divergences are developed by \citet{reidwilliamson2011,garciagarciawilliamson2012,duchietal2018}. In particular, \citet{vanrooyenwilliamson2015} relate the increase in minimum risk from replacing observations by representations to posterior regret and deficiency. These representations characterize the magnitude of information loss. The question addressed here concerns the simultaneous residual matches underlying it and their behavior when a statistic refines a report. I distinguish throughout between the known statistical information identities and the additional conclusions about the optimal plans.

The geometry of \citet{williamsoncranko2024} associates information measures with support functions of sets determined by loss functions. Here the geometry is formulated on action-specific loss measures and their common submeasures. Section~\ref{sec:preserve} relates the representation to decision preservation and successive processing, while Appendix~\ref{supp-sec:likelihood} records the links to conditional posterior regret, likelihood-ratio geometry, multidistribution divergences and Le Cam's deficiency. In particular, the present analysis fixes a prior and a loss function, rather than comparing experiments uniformly across bounded decision problems.

The matching construction is related to maximal coupling \citep{lindvall1992,thorisson2000} and partial optimal transport \citep{figalli2010}. It extends the partial-matching interpretation of the Neyman--Pearson lemma in \citet{tabri2026np}. The finite-partition reduction uses a lifting principle also familiar from sharp bounds under incomplete information; see \citet{tabri2026fh}. Unlike the latter setting, the experiment is specified here: the bounds concern properties of alternative optimal plans, not an unknown full-data distribution.

Optimal transport formulations of adversarial classification provide another connection. \citet{pydijog2020} relate binary adversarial risk to optimal coupling, and \citet{garciatrillosetal2023} develop generalized barycenter and multimarginal formulations of multiclass adversarial classification; see also \citet{garciatrillosgarciatrillos2025}. The present problem concerns residual loss measures under a specified common parameter-independent reporting kernel rather than adversarial perturbations subject to transportation costs. No metric on the original observation space is required. The additional source-allocation and refinement results concern optimal plans for this specified kernel. For ordered convex decisions, the threshold representation is also related to the elementary-score decompositions of \citet{ehmetal2016}; the additional conclusion here is a binary construction of a maximal multimarginal plan.

Section~\ref{sec:motivation} gives a simple motivating experiment. Sections~\ref{sec:matching} and~\ref{sec:processing} develop the matching representation; Section~\ref{sec:structure} characterizes optimal plans and their source allocations. Section~\ref{sec:preserve} studies decision preservation and successive processing, and Section~\ref{sec:refinement} characterizes the value of additional statistics. Section~\ref{sec:conflicts} investigates incompatibility and ordered convex losses. Section~\ref{sec:illustrations} develops two illustrations and Section~\ref{sec:discussion} concludes.

\section{A motivating statistical experiment}\label{sec:motivation}
Consider classification into three equally probable classes under zero--one loss. Suppose the original observation $X$ reveals the class, so that minimum Bayes risk is zero. Two statistics of $X$ are considered. The first, $Y_A$, pools classes 1 and 2 while distinguishing class 3; the second, $Y_B$, pools classes 2 and 3 while distinguishing class 1. Under either statistic, the minimum probability of misclassification is $1/3$ (ties may be resolved arbitrarily). Hence the increases in minimum Bayes risk are identical.

Does this imply that the two statistics lose the same information for the classification problem? Consider two additional binary statistics, $T_1(X)=\one_{\{X=1\}}$ and $T_3(X)=\one_{\{X=3\}}$. The pair $(Y_A,T_1)$ identifies the original class, whereas $T_3$ is already a function of $Y_A$ and cannot improve its minimum risk. Conversely, $T_3$ restores the lost information under $Y_B$ and $T_1$ adds nothing. Thus equal losses in minimum Bayes risk need not imply equal values of retaining an additional statistic.

\begin{table}[htbp]
\centering
\caption{Increase in minimum classification risk before and after retaining an additional binary statistic.}\label{tab:motivating}
\begin{tabular}{lccc}
\hline
Original summary & No addition & Add $T_1$ & Add $T_3$\\\hline
$Y_A$ & $1/3$ & $0$ & $1/3$\\
$Y_B$ & $1/3$ & $1/3$ & $0$\\\hline
\end{tabular}
\end{table}

In this example the original observations pooled by a statistic are evident. More generally a report may be generated stochastically, the original observation space may be continuous, and more than two original observations with incompatible optimal actions may contribute to an increase in minimum Bayes risk. Can one describe the structure of these contributions in a way that accounts for the value of retaining additional statistics? The following sections develop such a representation.

\section{Bayes risk and a maximal partial-matching problem}\label{sec:matching}

To answer this question, I first distinguish the losses that are unavoidable even when decisions are based on the original observations from the additional losses associated with choosing suboptimal actions. I develop this distinction by representing minimum Bayes risk as the greatest mass that can be matched simultaneously across the loss measures associated with all available actions at the same observation. Removing this common mass yields residual loss measures through which I subsequently study the effects of processing. 

Let $\Theta$ be a measurable parameter space and let $(\X,\mathcal B_X)$ be a standard Borel sample space. The experiment $\calE=\{P_\theta:\theta\in\Theta\}$ is a measurable family of probability distributions on $\X$. Fix a prior $\Pi$ and a finite action set $\Ac=\{1,\ldots,k\}$, where $k\geq2$. For each action $a$, let $L(\theta,a)\geq0$ be real-valued, measurable and satisfy $\int L(\theta,a)\Pi(d\theta)<\infty$. A nonrandomized measurable decision rule $\delta:\X\to\Ac$ has Bayes risk
\begin{equation}\label{eq:risk}
r_{\calE}(\Pi,\delta)=\int_\Theta\int_\X
 L(\theta,\delta(x))P_\theta(dx)\Pi(d\theta).
\end{equation}
Its minimum is  \(\displaystyle V_{\calE}=\inf_{\delta:\X\rightarrow \Ac,\text{\,measurable}}r_{\calE}(\Pi,\delta)\).

For each action, introduce the finite \emph{loss-weighted measure}
\begin{equation}\label{eq:nu}
\nu_a(B)=\int_\Theta L(\theta,a)P_\theta(B)\Pi(d\theta),
\qquad B\in\mathcal B_X.
\end{equation}
This measure assigns to an observed set the prior-weighted expected loss incurred if action $a$ is chosen there. It need not have unit mass. If $D_a$ is the set where a decision rule chooses action $a$, i.e., $D_a=\{x\in\mathcal X:\delta(x)=a\}$,
then $\{D_a:a\in\Ac \}$ is a partition of $\mathcal X$ and $r_{\calE}(\Pi,\delta)=\sum_a\nu_a(D_a)$. Because every measurable partition of the sample space indexed by the actions (with possibly empty elements) determines a measurable decision rule, and conversely, minimizing the Bayes risk over measurable decision rules is equivalent to minimizing the above objective over all such partitions.

Rather than assigning each observation to a single action, consider how much mass the action-specific loss measures have in common at identical observations. Because this mass is common to all actions, it represents losses that cannot be avoided through the choice of an action. To formalize this idea, recall that a measure $\gamma$ on $(\X,\mathcal B_X)$ is a \emph{submeasure} of $\nu_a$, written $\gamma\leq\nu_a$, if $\gamma(B)\leq\nu_a(B)$ for every measurable set $B\in\mathcal B_X$. To formulate the problem of matching mass common to all the action-specific loss measures at identical observations, consider the $k$-fold product space $\X^k$. Each point $(x_1,\ldots,x_k)\in\X^k$ has one coordinate for each of the $k$ action-specific loss measures. The diagonal of this product space is the set
\[
\Delta_{\X}
=\{(x_1,\ldots,x_k)\in\X^k:
  x_1=\cdots=x_k\}.
\]
Thus, a point lies on the diagonal precisely when all $k$ coordinates represent the same observation.

Write $\mathcal M_+(\X^k)$ for the finite nonnegative measures on $\X^k$. Consider a measure $\pi\in\mathcal M_+(\X^k)$ whose $a$th marginal, denoted by $\pi_a$, satisfies $\pi_a\leq\nu_a$ for each $a\in\Ac$. These inequalities ensure that $\pi$ describes a joint matching of mass across the $k$ loss measures without exceeding the mass available from any one of them. In optimal transport terminology, such a measure $\pi$ is called a \emph{partial transport plan}. Because we seek to match mass at identical observations, we are interested in the mass that $\pi$ assigns to the diagonal $\Delta_{\X}$. This leads to the maximal partial matching problem
\begin{equation}
\sup_{\substack{\pi\in\mathcal M_+(\X^k)\\
                 \pi_a\leq\nu_a,\ \forall a}}
\int_{\X^k}\mathbf{1}_{\Delta_{\X}}\,d\pi.
\label{eq:diagonal}
\end{equation}

The measure $\pi$ need not use all the mass
available from each action-specific loss
measure. The objective counts only the mass
assigned to the diagonal, where all coordinates
correspond to the same observation. To understand this matching, consider the
measure on $\X$ defined by
\[
\gamma_\pi(B)
=
\pi\bigl(\{(x,\ldots,x):x\in B\}\bigr),
\qquad B\in\mathcal B_{\X}.
\]
Thus, $\gamma_\pi(B)$ records the mass that
$\pi$ matches across all $k$ loss measures
at identical observations belonging to $B$.
Since every coordinate agrees on the diagonal,
$\gamma_\pi$ is dominated by each marginal
$\pi_a$, and hence by each $\nu_a$.

Conversely, any measure $\gamma$ on $\X$ satisfying $\gamma\leq\nu_a$ for every $a\in\Ac$ defines a feasible partial transport plan concentrated on the diagonal, by assigning mass $\gamma(B)$ to the points $(x,\ldots,x)$ with $x\in B$. The matching problem therefore reduces to maximizing the total mass of a measure that is dominated by every action-specific loss measure. To solve this problem, consider the greatest lower bound of the finite collection of measures $\{\nu_a:a\in\Ac\}$ with respect to the partial order $\leq$. That is, a measure that is dominated by every $\nu_a$ and that dominates every other measure with this property. I refer to this measure as the \emph{greatest common submeasure} of the action-specific loss measures.

Let $\rho=\sum_a\nu_a$ and $f_a=d\nu_a/d\rho$. Denote the greatest common submeasure by $\gamma^*=\bigwedge_a\nu_a$; explicitly,
\begin{equation}\label{eq:meet}
\dd\gamma^*=\min_a f_a\dd\rho,\qquad
\gamma^*(\X)=\int_\X\min_a f_a\dd\rho.
\end{equation}
The symbol $\wedge$ denotes the greatest common submeasure, not an intersection of sets. Thus the common mass is the largest amount that can be matched \emph{simultaneously} across all $k$ loss measures along the diagonal.

This is a zero-cost instance of partial optimal transport. In the two-marginal Euclidean problem with a quadratic transportation cost, \citet{figalli2010} studies the problem of matching a \emph{prescribed} amount of mass. The greatest common mass is the threshold up to which that amount can be matched on the diagonal at zero cost. Beyond that threshold, matching requires transport between distinct points; Figalli investigates this richer regime and the geometry of active transport regions. The present problem is different: I determine the maximal zero-cost mass for a finite collection of loss measures and ask how that threshold changes when observations are processed. Because I distinguish only between coincident and distinct observations, rather than between different degrees of separation among observations, the indicator function of the diagonal suffices for this purpose. There is therefore no need to specify a metric on the observation space.\footnote{ This choice of transportation cost is familiar from the optimal transport representation of the total variation distance between two probability measures, where the cost is zero for coincident observations and one otherwise. Indeed, when $k=2$ and $\nu_1$ and $\nu_2$ are probability measures, the value of \eqref{eq:diagonal} is one minus their total variation distance. The formulation in \eqref{eq:diagonal} extends this matching interpretation to a finite collection of measures that need not have equal total masses.}

Because a decision rule must select an action at each
observation $x\in\mathcal X$, it is natural to relate the maximal common
mass to the minimum expected loss. The following
proposition establishes that these quantities coincide
and shows that the dual variables of the partial-matching
problem have a direct statistical interpretation as
randomized decision rules.
\begin{proposition}[Matching and Bayes decisions]
\label{prop:bayes}
The optimal Bayes risk, $V_{\calE}$, equals the maximal mass that can be matched simultaneously across the action-specific loss measures at identical observations. Moreover, the maximal partial-matching problem~\eqref{eq:diagonal} admits the following normalized dual representation:
\begin{equation}
V_{\calE}=
\sup_{\substack{\pi\in\mathcal M_+(\X^k)\\
                \pi_a\leq\nu_a,\ a\in \Ac}}
\int_{\X^k}\one_{\Delta_{\X}}\dd\pi=
\inf_{\substack{\psi_a:\X\to[0,1]\\
                \sum_{a=1}^k\psi_a=1}}
\sum_{a=1}^k\int_\X\psi_a\dd\nu_a=\gamma^*(\X).
\label{eq:bayesdual}
\end{equation}
Both the primal and dual problems attain
their optimal values. A normalized dual
solution $\psi=(\psi_1,\ldots,\psi_k)$
is optimal if and only if, for
$\rho$-almost every $x$, it assigns
positive probability only to actions
minimizing $f_a(x)=d\nu_a/d\rho(x)$.
In particular, a nonrandomized optimal
Bayes decision rule exists.
\end{proposition}

\begin{proof}
I first derive the dual problem. Let
$u_1,\ldots,u_k$ be nonnegative measurable
functions on $\X$ satisfying
\(
\sum_{a=1}^k u_a(x)\geq 1,
\; x\in\X.
\)
For every $(x_1,\ldots,x_k)\in\X^k$,
\(
\one_{\Delta_{\X}}(x_1,\ldots,x_k)
\leq \sum_{a=1}^k u_a(x_a).
\)
Indeed, the sum is at least one when all
coordinates coincide, and is nonnegative
otherwise. Consequently, every feasible
joint measure $\pi$ in \eqref{eq:diagonal}
satisfies
\begin{align*}
\int_{\X^k}\one_{\Delta_{\X}}\dd\pi
\leq \sum_{a=1}^k
       \int_{\X^k}u_a(x_a)\dd\pi=\sum_{a=1}^k\int_\X u_a\dd\pi_a\leq\sum_{a=1}^k\int_\X u_a\dd\nu_a.
\end{align*}
The last inequality follows from the
marginal restrictions $\pi_a\leq\nu_a$.
Minimizing this upper bound gives the
dual problem
\(
D=
\inf\{                
\sum_{a=1}^k\int_\X u_a\dd\nu_a, u_a\geq0\;\forall a,\sum_a u_a\geq1\}.
\)

This dual can be normalized without
changing its value. For any feasible
collection $(u_1,\ldots,u_k)$ with finite
objective, let $s(x)=\sum_a u_a(x)\geq1$
and define $\psi_a(x)=u_a(x)/s(x)$ for each $a\in\Ac$.
Then $\psi_a\geq0\;\forall a$, $\sum_a\psi_a=1$,
and $\psi_a\leq u_a\;\forall a$. Because the measures
$\nu_a$ are nonnegative, normalization
cannot increase the objective. Conversely,
every normalized collection is feasible
for the original dual. The normalized and unnormalized dual problems therefore have the same value.

To evaluate this infimum, recall that
$\rho=\sum_a\nu_a$ and
$f_a=d\nu_a/d\rho$. For every normalized
collection,
\begin{align*}
\sum_{a=1}^k\int_\X\psi_a\dd\nu_a
=\int_\X\sum_{a=1}^k
       \psi_a(x)f_a(x)\dd\rho(x)\geq\int_\X\min_a f_a(x)\dd\rho(x).
\end{align*}
Equality is attained by assigning all
weight to an action with the smallest
density $f_a(x)$. Because the action set
is finite, choosing the smallest index
among the minimizers gives a measurable
selection. Therefore,
\(
D=\int_\X\min_a f_a\dd\rho
=\gamma^*(\X).
\)

It remains to establish attainment
in the primal problem. Let
$d:\X\to\X^k$ be the diagonal mapping
$d(x)=(x,\ldots,x)$, and define
$\pi^*=\gamma^*\circ d^{-1}$.
This joint measure is concentrated on
$\Delta_{\X}$, and each of its marginals
equals $\gamma^*\leq\nu_a$. Hence
$\pi^*$ is feasible and
\(
\int_{\X^k}\one_{\Delta_{\X}}\dd\pi^*
=\gamma^*(\X)=D.
\)
Together with the dual upper bound,
this proves equality and attainment
of the primal and dual values.

Finally, for a measurable decision rule
$\delta$, the Bayes risk equals
\(\displaystyle
r_{\calE}(\Pi,\delta)
=\int_\X f_{\delta(x)}(x)\dd\rho(x).
\)
Choosing an action with the smallest
density at each observation therefore
attains $\gamma^*(\X)$ and establishes
$V_{\calE}=D$.
\end{proof}

The normalized potentials in \eqref{eq:bayesdual} are randomized decision rules: $\psi_a(x)$ is the probability of choosing action $a$ given $x$.

Define the \emph{residual loss measures}
\begin{equation}\label{eq:residual}
R_a=\nu_a-\gamma^*,\qquad a\in\Ac.
\end{equation}
Since the sets $D_a$ defined above form a
measurable partition of $\X$, the Bayes-risk
objective admits the decomposition
\begin{equation}\label{eq:riskdecomp}
r_{\calE}(\Pi,\delta)=\sum_{a=1}^k\nu_a(D_a)=\gamma^*(\X)+\sum_{a=1}^kR_a(D_a).
\end{equation}
Thus, the common component contributes the same
amount to the Bayes risk under every decision
rule. Only the residual contribution depends
on the selected actions. Proposition~\ref{prop:bayes}
shows that an optimal rule makes this additional
contribution zero.

The residual measures satisfy
$\bigwedge_{a\in\Ac}R_a=0$, where
the right-hand side denotes the zero measure. Indeed, their densities satisfy
\(\displaystyle
\frac{dR_a}{d\rho}(x)
=f_a(x)-\min_{b\in\Ac}f_b(x),
\)
and consequently
\(\displaystyle
\min_{a\in\Ac}\frac{dR_a}{d\rho}(x)=0
\;\text{for $\rho$-almost every }x.
\)
Thus, at almost every observation, at least
one action has zero residual density, although
the action may depend on the observation.
Consequently, no positive mass can be matched
simultaneously across all the residual measures
at identical observations. For two actions, this condition is equivalent to
mutual singularity of the residual measures, as
in the partial-matching derivation of the
Neyman--Pearson lemma in~\cite{tabri2026np}.
With three or more actions, pairwise overlap
may remain even though no positive mass can
be matched simultaneously across all residual
measures.

To interpret the residual measures statistically,
consider the joint prior--sampling probability
measure
\(
\mathbb P_\Pi(d\theta,dx)
=\Pi(d\theta)P_\theta(dx)
\)
on $\Theta\times\X$. Its marginal distribution
on $\X$ is the prior predictive measure
\[
 Q_X(B)=\int_\Theta P_\theta(B)\Pi(d\theta).
\]
Relative to $Q_X$, the residual measures have
densities
\begin{equation}\label{eq:regret}
\begin{aligned}
\frac{dR_a}{dQ_X}(x)
&=m_a(x)-\min_{b\in\Ac}m_b(x),\;\text{where}\\
m_a(x)
&=\EE_{\mathbb P_\Pi}
  [L(\theta,a)\mid X=x].
\end{aligned}
\end{equation}
Thus, the residual density is the additional
conditional expected loss, or \emph{regret},
from selecting action $a$ instead of an
optimal action at observation $x$.
It vanishes wherever action $a$ is optimal,
up to $Q_X$-null sets. This interpretation
will be useful when the observation is processed.

\section{Processing creates new residual matches}\label{sec:processing}

The residual measures \eqref{eq:residual} constructed in Section~\ref{sec:matching} have no simultaneous common mass. Does this property survive processing? To investigate this question, let $K$ be a Markov kernel from $\X$ to another
standard Borel space $\Y$. Conditional on $X=x$,
the reported observation $Y$ has distribution
$K(\cdot\mid x)$, independently of the parameter.
For any finite nonnegative measure $\mu$ on $\X$,
its image under $K$ is the measure on $\Y$
defined by
\[
(\mu K)(B)
=\int_\X K(B\mid x)\,\mu(dx),
\qquad B\in\mathcal B_\Y.
\]
Since $K(\Y\mid x)=1$ and $K(B\mid x)\geq0$,
the kernel preserves total mass and domination:
$(\mu K)(\Y)=\mu(\X)$, and $\mu\leq\nu$
implies $\mu K\leq\nu K$.
The processed experiment $\calF=\calE K$
has distributions $P_\theta K$, and its
action-specific loss measures are $\nu_aK$.
The minimum Bayes risk under the processed
experiment is
\[
V_{\calF}
=
\inf_{\delta:\Y\to\Ac}
\int_\Theta\int_\Y
L(\theta,\delta(y))
(P_\theta K)(dy)\Pi(d\theta),
\]
where the infimum is over measurable
decision rules based on the reported
observation.

Since the kernel preserves domination, $\gamma^*K\leq\nu_aK$ for every $a\in\Ac$. Thus $\gamma^*K$ is a \emph{common submeasure} of the processed loss measures, but need not be their greatest common submeasure. To identify the additional common mass created by processing, define

\begin{equation}\label{eq:xi}
\Xi_K=
\left(\bigwedge_{a\in\Ac}\nu_aK\right)
-\gamma^*K.
\end{equation}
This measure is nonnegative because
$\gamma^*K\leq\nu_aK$ for every action.
Moreover, applying $K$ to the decomposition
$\nu_a=\gamma^*+R_a$ gives
$\nu_aK=\gamma^*K+R_aK$.
Since the same measure $\gamma^*K$ is
contained in every transformed loss measure,
taking their greatest common submeasure yields
\[
\bigwedge_{a\in\Ac}\nu_aK
=
\gamma^*K+
\bigwedge_{a\in\Ac}(R_aK).
\]
This identity follows by taking the pointwise
minimum of their densities with respect to a
common dominating measure. Consequently,
\begin{equation}\label{eq:xires}
\Xi_K=\bigwedge_{a\in\Ac}(R_aK).
\end{equation}
Thus, $\Xi_K$ is the greatest common
submeasure of the transformed residual
loss measures. The aim is to show that
its total mass $\Xi_K(\Y)$ equals the
increase in minimum Bayes risk,
$V_{\calF}-V_{\calE}$, and to explain
how residual losses associated with
different original observations contribute
to this increase.

To that end, I next represent this matching by a joint measure. For each action $a$, define $S_a(dx,dy)=R_a(dx)K(dy\mid x)$ on $\X\times\Y$. It records the residual loss associated with action $a$ at the original observation $x$ together with the report $y$ that can be generated from it. Its marginal on the reported observation is $R_aK$.

A \emph{joint matching measure} $\Lambda$ is a nonnegative measure on $\X^k\times\Y$. A point $(x_1,\ldots,x_k,y)$ records one original observation for each action and a report shared by all of them. For action $a$, consider the coordinate projection
\(
q_{aY}(x_1,\ldots,x_k,y)=(x_a,y).
\)
This is a measurable, surjective map onto $\X\times\Y$ when $\X$ is nonempty. The \emph{marginal} $\Lambda_{aY}$ is the image of $\Lambda$ under $q_{aY}$: for a measurable $B\subseteq\X\times\Y$, it assigns mass $\Lambda(q_{aY}^{-1}(B))$ to $B$. Constructing $\Lambda$ with specified or bounded marginals is sometimes called \emph{lifting} those marginals to a joint space; it does not mean reconstructing the original observation from the report. I require $\Lambda_{aY}\leq S_a$ for every action, so that no joint match uses more residual mass than is available from any action. The resulting problem is
\begin{equation}\label{eq:lift}
P_K=\sup_{\substack{\Lambda\in\M_+(\X^k\times\Y)\\
\Lambda_{aY}\leq S_a,\ \forall a}}
\Lambda(\X^k\times\Y).
\end{equation}
Unlike \eqref{eq:diagonal}, this joint measure need not match identical original observations. It may draw the residual for each action from a different $x_a$, provided every contribution is compatible with the \emph{same} report $y$. This is the geometric mechanism of information loss: the observation channel can make distinct sources of residual loss indistinguishable to the decision maker.

\begin{theorem}[Residual matching under data processing]\label{thm:main}
For the finite-action Bayesian problem above and any Markov kernel $K$, the following conclusions hold.

The measure $\Xi_K$ in \eqref{eq:xi} is nonnegative and equals the greatest common transformed residual measure in \eqref{eq:xires}. The lifted partial-matching problem \eqref{eq:lift} attains its maximum, and
\begin{equation}\label{eq:mainvalue}
P_K=\Xi_K(\Y)=V_{\calF}-V_{\calE}.
\end{equation}
Moreover, its normalized dual is
\begin{equation}\label{eq:liftdual}
D_K=\inf_{\substack{\psi_a:\Y\to[0,1]\\\sum_a\psi_a=1}}
\sum_{a=1}^k\int_\Y\psi_a(y)\,(R_aK)(dy),
\end{equation}
with $P_K=D_K$ and attainment on both sides. An optimal dual potential selects only actions minimizing the conditional residual loss given $Y$. For an optimal primal plan $\Lambda^*$ and dual potential $\psi^*$,
\begin{equation}\label{eq:cs}
\int_{\X\times\Y}\psi_a^*(y)\,
\dd(S_a-\Lambda^*_{aY})(x,y)=0
\quad(a\in\Ac).
\end{equation}
\end{theorem}
\begin{proof}
The relation \eqref{eq:xires} follows by substituting $\nu_a=\gamma^*+R_a$ into \eqref{eq:xi}. Taking total masses and using Proposition~\ref{prop:bayes} gives $\Xi_K(\Y)=V_{\calF}-V_{\calE}$.

For any feasible $\Lambda$, its $\Y$-marginal $\eta$ is dominated by every $R_aK$. Hence, $\eta$ is a common submeasure of the measures $R_aK$, and therefore $\eta\leq\Xi_K$ by the definition of their greatest common submeasure. Because the total mass of $\Lambda$ equals that of its $\Y$-marginal, it follows that
\(
 \Lambda(\X^k\times\Y)
 =\eta(\Y)
 \leq\Xi_K(\Y).
\)
Taking the supremum over all feasible $\Lambda$ yields $P_K\leq\Xi_K(\Y)$. Conversely, the common reported marginal $\Xi_K$ can be placed back on the joint space using the conditional distributions of the original observations. On standard Borel spaces, disintegrate $S_a$ in the form
\(
S_a(dx,dy)=H_a(dx\mid y)(R_aK)(dy).
\)
To attain the upper bound, I construct a joint
measure by combining the conditional distributions
$H_a(\cdot\mid y)$ over their greatest common
reported submeasure $\Xi_K$. One such construction
takes the original observations to be conditionally
independent given the common report $y$, yielding
\begin{equation}\label{eq:optimalplan}
\Lambda^*(dx_1,\ldots,dx_k,dy)
=
\Xi_K(dy)\prod_{a=1}^k H_a(dx_a\mid y).
\end{equation}
For each action $a$, the corresponding
$(x_a,y)$-marginal is
\[
\Lambda^*_{aY}(dx_a,dy)
=
H_a(dx_a\mid y)\Xi_K(dy)
\leq S_a(dx_a,dy),
\]
where the inequality follows from
$\Xi_K\leq R_aK$. Thus, $\Lambda^*$ is
feasible and has total mass $\Xi_K(\Y)$.
This establishes primal attainment.
Conditional independence is used only to
construct one optimal plan; it is not a
requirement of the matching problem.

The normalized dual follows by the same
marginal-domination argument as in
Proposition~\ref{prop:bayes}. Let $\psi_a$
be nonnegative measurable functions on $\Y$
satisfying $\sum_a\psi_a(y)=1$.
For any feasible $\Lambda$, its $\Y$-marginal
$\eta$ satisfies $\eta\leq R_aK$ for every
action. Consequently,
\begin{align}\label{eq:gap}
\Lambda(\X^k\times\Y)=\sum_{a=1}^k\int_\Y\psi_a\,d\eta\leq\sum_{a=1}^k\int_\Y\psi_a\,d(R_aK).
\end{align}
This gives the normalized dual upper bound
in~\eqref{eq:liftdual}.

Writing $s_a=d(R_aK)/dQ_Y$, the dual
objective is minimized pointwise by
selecting an action with the smallest
$s_a(y)$, breaking ties measurably.
Its minimum is
\(
\int_\Y\min_a s_a(y)\,Q_Y(dy)
=\Xi_K(\Y).
\)
Because the primal construction attains this
same value, the normalized dual is exact,
and both problems attain their optima.
Equality in~\eqref{eq:gap} then yields
the complementary-slackness condition
\eqref{eq:cs}.
\end{proof}

The dual has a direct statistical meaning.
To make the conditioning explicit, let
\[
\mathbb P_{\Pi,K}(d\theta,dx,dy)
=
\Pi(d\theta)P_\theta(dx)K(dy\mid x)
\]
denote the joint prior--sampling--processing
probability measure. Its marginal distribution
on $\Y$ is $Q_Y=Q_XK$. Using
\eqref{eq:regret}, the transformed residual
density satisfies
\begin{equation}\label{eq:condreg}
s_a(y)=
\EE_{\mathbb P_{\Pi,K}}
\left[
m_a(X)-\min_{b\in\Ac}m_b(X)
\mid Y=y
\right],
\; Q_Y\text{-a.e.}
\end{equation}
All actions share the same subtracted
conditional term. Consequently, an action
minimizing $s_a(y)$ also minimizes
$\EE_{\mathbb P_{\Pi,K}}
[L(\theta,a)\mid Y=y]$.
Thus, the optimal dual rule is the Bayes rule
based on the reported observation.
An action attaining $\min_a s_a(y)$ has
the smallest transformed residual density
at $y$ and therefore limits the amount
of mass that can be matched simultaneously
across all actions. I refer to such an
action as a \emph{limiting action}.
Complementary slackness shows that,
wherever an optimal dual rule assigns
positive probability to a limiting action,
the matching plan exhausts the residual
measure available for that action.
Thus, the optimal statistical decision
also identifies which residual loss
measure limits the common matching.

The joint matching has two further properties. First, although the optimal partial transport plan need not be unique, its $\Y$-marginal is uniquely determined. To see this, let $\Lambda^*$ be any optimal plan and recall from the proof of Theorem~\ref{thm:main} that $\Lambda_Y^*\leq\Xi_K$. Thus, $\Xi_K-\Lambda_Y^*$ is a finite nonnegative measure. Moreover, by the optimality of $\Lambda^*$,
\(
 \Lambda_Y^*(\Y)
 =\Lambda^*(\X^k\times\Y)
 =P_K
 =\Xi_K(\Y).
\)
It follows that the measure $\Xi_K-\Lambda_Y^*$ has zero total mass. Because a nonnegative measure with zero total mass is identically zero, we obtain $\Lambda_Y^*=\Xi_K$. Thus, although there may be several ways of matching residual mass originating at distinct original observations, the amount of residual mass matched at each measurable set of reported observations is the same under every optimal plan.

Second, a feasible plan cannot match positive residual mass originating from the same observation across all actions. To see this, let
\(
 G_a=\left\{x\in\X:
 \frac{dR_a}{d\rho}(x)>0\right\}.
\)
Each residual measure $R_a$ is concentrated on $G_a$. As established in Section~\ref{sec:matching},
\(
 \rho\left(\bigcap_{a\in\Ac}G_a\right)=0,
\)
because at almost every observation at least one residual density vanishes. Moreover, the $x_a$-marginal of any feasible plan $\Lambda$ is dominated by $R_a$. Hence, for $\Lambda$-almost every $(x_1,\ldots,x_k,y)$, the original observation $x_a$ associated with action $a$ belongs to $G_a$ for every $a\in\Ac$. If all these original observations coincide, their common value must belong to $\bigcap_{a\in\Ac}G_a$. Because this intersection has zero $\rho$-measure and each $R_a$ is absolutely continuous with respect to $\rho$, no feasible plan can assign positive mass to such tuples. Thus,
\(
 \Lambda\bigl(\{(x_1,\ldots,x_k,y):
 x_1=\cdots=x_k\}\bigr)=0.
\)
Thus any positive residual match involves at least two distinct original observations compatible with the same report.

\section{The structure of optimal residual matches}\label{sec:structure}

Theorem~\ref{thm:main} identifies the amount of newly matched residual mass associated with each measurable set of reported observations. Does it also identify the original observations from which this mass originates? To answer this question, I first distinguish between the selection of the action-specific residual submeasures to be matched and the manner in which they are jointly matched. I then investigate which features of the origins of the matched residual mass are uniquely determined and derive sharp bounds for those that are not.

\subsection{Characterization of optimal plans}\label{sec:allplans}
Let $\mathcal O_K$ denote the set of maximizers of \eqref{eq:lift}. For each action define
\begin{equation}\label{eq:Ca}
 \mathcal C_a=\{M\in\M_+(\X\times\Y):M\leq S_a,\ M_Y=\Xi_K\}.
\end{equation}
The first restriction specifies the available residual resources, while the second specifies how much must be matched at each report. Write $\mathcal G(M_1,\ldots,M_k)$ for the set of all finite nonnegative measures $\Lambda$ on $\X^k\times\Y$ whose $(x_a,y)$-marginal is $M_a$ for every $a\in\Ac$.

\begin{proposition}[Optimal matching plans]\label{prop:allplans}
Each $\mathcal C_a$ is nonempty, every collection $(M_a)_a\in\prod_a\mathcal C_a$ admits a joint measure with the prescribed marginals, and
\begin{equation}\label{eq:allplans}
 \mathcal O_K=\bigcup_{(M_a)_a\in\prod_a\mathcal C_a}\mathcal G(M_1,\ldots,M_k).
\end{equation}
\end{proposition}
\begin{proof}
Theorem~\ref{thm:main} ensures that $\mathcal O_K$ is nonempty. For every $\Lambda^*\in\mathcal O_K$, the marginals $M_a=\Lambda^*_{aY}$ belong to $\mathcal C_a$ by feasibility and the equality $\Lambda_Y^*=\Xi_K$. This establishes nonemptiness of each $\mathcal C_a$ and the inclusion of $\mathcal O_K$ in the union in \eqref{eq:allplans}.

Conversely, take any collection $(M_a)_a\in\prod_a\mathcal C_a$. If $\Xi_K=0$, all $M_a$ are zero and the zero measure belongs to $\mathcal G(M_1,\ldots,M_k)$. Otherwise let $H_a^M$ be the probability kernel from the disintegration of $M_a$ with respect to $\Xi_K$. Form the joint measure $\Xi_K(dy)\prod_a H_a^M(dx_a\mid y)$. Because the $H_a^M$ are probability kernels, integrating out the other original observations gives the prescribed marginal $M_a$ for each action. Thus $\mathcal G(M_1,\ldots,M_k)$ is nonempty. Every measure in this set is feasible because $M_a\leq S_a$ and has report marginal $\Xi_K$, so it is optimal by \eqref{eq:mainvalue}. This proves the reverse inclusion. Appendix~\ref{supp-sup:allplans} gives the argument on measurable rectangles in greater detail.
\end{proof}
Proposition~\ref{prop:allplans} identifies two possible sources of nonuniqueness among optimal partial transport plans. The first concerns which portions of the action-specific residual measures are matched, as represented by the choice of $M_a\in\mathcal C_a$ for each $a\in\Ac$. The second concerns how the residual mass originating at different original observations is jointly matched at a common report, as represented by the choice of $\Lambda\in\mathcal G(M_1,\ldots,M_k)$ for a given collection $(M_a)_a$. Because Proposition~\ref{prop:allplans} establishes that $\mathcal G(M_1,\ldots,M_k)$ is nonempty for every admissible collection $(M_a)_a$, the first source of nonuniqueness can be investigated without specifying how the selected submeasures are jointly matched. Regardless of these choices, the amount of newly matched residual mass associated with each measurable set of reported observations is uniquely determined by $\Xi_K$.

Despite these two sources of nonuniqueness, are there portions of the action-specific residual measures for which the selection of mass to be matched is uniquely determined? To address this question, recall that $r_a=m_a-\min_b m_b$ is the residual loss associated with action $a$, and write $J(dx,dy)=Q_X(dx)K(dy\mid x)$ for the joint distribution of the original and reported observations. Thus, $S_a(dx,dy)=r_a(x)J(dx,dy)$.

Let $s_a=d(R_aK)/dQ_Y$ denote the density of the processed residual measure associated with action $a$, and recall that the density of $\Xi_K$ with respect to $Q_Y$ is $g=\min_a s_a$. Consider the set
\(
 C_a^*=\{y\in\Y:s_a(y)=g(y)\}.
\)
For reports in $C_a^*$, the residual mass available from action $a$ coincides with the greatest common residual mass across all actions. I refer to action $a$ as a \emph{limiting action} at such reports. Because an optimal plan must match the greatest common residual mass, one would expect it to use all the residual mass available from a limiting action.

Indeed, for any optimal plan $\Lambda^*$, feasibility implies that $\Lambda_{aY}^*\leq S_a$. Consequently, the measure
\(
 \left.S_a\right|_{\X\times C_a^*}
 -
 \left.\Lambda_{aY}^*\right|_{\X\times C_a^*}
\)
is nonnegative. Moreover, because the $\Y$-marginals of $S_a$ and $\Lambda_{aY}^*$ are $R_aK$ and $\Xi_K$, respectively, the total mass of this difference is
\(
 (R_aK)(C_a^*)-\Xi_K(C_a^*)
 =\int_{C_a^*}(s_a-g)\,dQ_Y=0.
\)
It follows that every optimal plan satisfies
\begin{equation}\label{eq:exhaust}
 \left.\Lambda_{aY}^*\right|_{\X\times C_a^*}
 =
 \left.S_a\right|_{\X\times C_a^*}.
\end{equation}
Thus, although the selection of residual mass to be matched need not be unique in general, it is uniquely determined on the set of reports for which the corresponding action is limiting.

This observation also provides a connection between the partial-matching representation and the residual losses incurred under a particular decision rule. To see this, recall that $s_a(y)$ is the conditional expected residual loss associated with selecting action $a$ given report $y$. Because the component of conditional expected loss removed in defining the residual losses is common to all actions, minimizing conditional expected loss is equivalent to minimizing conditional expected residual loss. Hence, an action is optimal given report $y$ precisely when it is a limiting action, for $Q_Y$-almost every $y$.

Now fix a Bayes rule $\delta_Y^*:\Y\to\Ac$ based on the reported observations. That is, $\delta_Y^*$ is a measurable decision rule satisfying
\(
 \delta_Y^*(y)\in\arg\min_{a\in\Ac}s_a(y)
\)
for $Q_Y$-almost every $y$. Because $\delta_Y^*$ selects a limiting action at almost every report, it follows from \eqref{eq:exhaust} that, for every optimal partial transport plan $\Lambda^*$,
\begin{equation}\label{eq:actualregret}
 r_{\delta_Y^*(y)}(x)J(dx,dy)
 =\sum_{a\in\Ac}
 \left.\Lambda^*_{aY}\right|_{\X\times\{y:\delta_Y^*(y)=a\}}.
\end{equation}
The measure on the left accounts for the expected residual losses incurred when decisions are made using the specified Bayes rule rather than an optimal rule based on the original observations. Its total mass is the increase in minimum Bayes risk, and its allocation over the original and reported observations is uniquely determined once the decision rule is specified.

The other action-specific matched submeasures have a different interpretation. They describe the residual losses associated with alternative actions that contribute to the common mass created by processing. Although they are essential to understanding why some residual losses become unavoidable regardless of which action is selected, they do not represent additional losses incurred under the specified decision rule.

\subsection{An exact reduction to source profiles}\label{sec:partitions}

Although the optimal partial transport plan need not be unique, some features of its source contributions are determined. Can one bound the mass originating from specified regions, such as regions where particular actions are optimal, without characterizing the entire set of plans? To answer this question, I reduce the problem to a finite-dimensional one at each report.

For each action $a\in\Ac$, let $(B_a^j)_{j\in I_a}$ be a finite measurable partition of $\X$, where $I_a=\{1,\ldots,n_a\}$ and $n_a$ denotes the number of elements in the partition. The partitions need not be the same across actions because the regions of interest may depend on the action. The index sets may equivalently be any finite sets of labels.

Write $\mathcal D=\prod_{a\in\Ac} I_a$, and for each \emph{source profile} $d=(d_1,\ldots,d_k)\in\mathcal D$, define
\(
 B_d=\prod_{a\in\Ac} B_a^{d_a}.
\)
The rectangles $B_d$ partition $\X^k$ according to the regions from which each action's matched residual mass originates.

To characterize the amount of residual mass that can be matched according to a given source profile, we first need to determine how much residual mass is available from each region for each action. For a measurable set $C\subseteq\Y$, the quantity $S_a(B_a^j\times C)$ is the residual mass associated with action $a$ that originates from region $B_a^j$ and gives rise to reports in $C$. Because the measure $S_a(B_a^j,\cdot)$ is absolutely continuous with respect to $Q_Y$, we may define its density as
\(
 s_{aj}(y)=\frac{d S_a(B_a^j,\cdot)}{dQ_Y}(y)
 =\EE_J[r_a(X)\one_{\{X\in B_a^j\}}\mid Y=y].
\)
Thus, $s_{aj}(y)$ represents the conditional expected residual loss associated with action $a$ that originates from region $B_a^j$, given report $y$. Because the regions form a partition of $\X$, we have $\sum_{j\in I_a}s_{aj}=s_a$. Consequently,
\(
 g(y)=\min_{a\in\Ac}\sum_{j\in I_a}s_{aj}(y)
\)
for $Q_Y$-almost every $y$.

Consider now an optimal partial transport plan $\Lambda^*$. For each source profile $d\in\mathcal D$, the measure $\Lambda^*(B_d,\cdot)$ records the amount of residual mass matched according to profile $d$ over measurable sets of reported observations. Because this measure is dominated by $\Lambda_Y^*=\Xi_K$, it is absolutely continuous with respect to $Q_Y$. Write
\(
 w_d(y)=\frac{d\Lambda^*(B_d,\cdot)}{dQ_Y}(y)
\)
for its density. The function $w_d$ therefore describes the allocation of matched residual mass associated with source profile $d$ over the reported observations.

Optimality requires the profile densities to sum to $g$; marginal domination limits the amount that can originate from each region. These restrictions define the conditional polytope

\begin{equation}\label{eq:polytope}
 \mathcal W(y)=
 \left\{
 w\in\mathbb R_+^{\mathcal D}:
 \sum_{d\in\mathcal D}w_d=g(y),\quad
 \sum_{d:d_a=j}w_d\leq s_{aj}(y)
 \quad\forall a\in\Ac,\ j\in I_a
 \right\}.
\end{equation}

Are these necessary restrictions also sufficient to realize the prescribed profile densities on the original spaces?

\begin{theorem}[Exact finite-partition reduction]\label{thm:partition}
The profile densities of the plans in $\mathcal O_K$ are exactly the measurable selections of $\mathcal W$, up to $Q_Y$-null sets. In particular, for every measurable function $w:\Y\to\mathbb R_+^{\mathcal D}$ satisfying $w(y)\in\mathcal W(y)$ for $Q_Y$-almost every $y$, there exists $\Lambda^w\in\mathcal O_K$ such that
\(
 \Lambda^w(B_d,dy)=w_d(y)Q_Y(dy)
\)
simultaneously for all $d\in\mathcal D$.
\end{theorem}

The necessity follows by summing the mass of a plan over the partition elements and applying its marginal domination restrictions. For sufficiency, disintegrate the restriction of $S_a$ to each $B_a^j\times\Y$ with respect to its report marginal. For each profile, distribute its prescribed mass over the corresponding regions using the product of these conditional probability kernels. The capacity inequalities ensure that the resulting action--report marginals are dominated by $S_a$, while the equality ensures that the report marginal is $\Xi_K$. The detailed proof, including verification of the profile densities, is in Appendix~\ref{supp-sup:thm:partition}.

This exact reduction is finite-dimensional even when $\X$ is continuous, although its number of components may be large. To study a particular feature of the matching, assign a real-valued score $c$ to each source profile. For example, an indicator score measures the mass associated with a specified collection of profiles. What are the smallest and largest attainable weighted masses?

\begin{corollary}[Sharp profile bounds]\label{cor:profiles}
Let $c:\mathcal D\to\mathbb R$ be a score function and let $C\subseteq\Y$ be measurable. For each action $a\in\Ac$, define the function $D_a:\X\to I_a$ by $D_a(x_a)=j$ whenever $x_a\in B_a^j$. Thus, the function $D=(D_1,\ldots,D_k)$ assigns to each tuple of original observations its source profile in $\mathcal D$.

The attainable values of
\(
 \int_{\X^k\times C}c(D)\,d\Lambda^*
\)
over $\Lambda^*\in\mathcal O_K$ form the closed interval with endpoints
\begin{equation}\label{eq:profilebounds}
 \int_C\min_{w\in\mathcal W(y)}
 \sum_{d\in\mathcal D}c(d)w_d\,Q_Y(dy),
 \qquad
 \int_C\max_{w\in\mathcal W(y)}
 \sum_{d\in\mathcal D}c(d)w_d\,Q_Y(dy).
\end{equation}
\end{corollary}

The proof of Corollary~\ref{cor:profiles} is given in Appendix~\ref{supp-sup:cor:profiles}.

Thus the sharp bounds on a given profile score can be obtained by linear optimization over $\mathcal W(y)$ at each report. When the bounds coincide, the score is invariant across optimal plans.

\subsection{Marginal and joint source contributions}\label{sec:sourcebounds}

Corollary~\ref{cor:profiles} establishes that sharp bounds on features of newly matched residual mass can be obtained through linear optimization over the conditional polytope $\mathcal W(y)$. Can explicit expressions for these bounds be obtained for particular features of interest?

Suppose, for example, that for each action $a\in\Ac$ we have identified a measurable region $B_a\subseteq\X$ from which residual mass may originate. Two questions arise naturally. First, how much of the matched residual mass associated with a particular action $a$ must originate from $B_a$, and how much could originate from this region? Second, how much residual mass can be jointly matched across all actions in such a way that the contribution associated with each action $a$ originates from its corresponding region $B_a$?

To answer these questions, it suffices to distinguish, for each action, between original observations belonging to $B_a$ and those belonging to its complement. Accordingly, consider the binary partition $B_a^1=B_a$ and $B_a^0=\X\setminus B_a$, indexed by $I_a=\{0,1\}$. The source profiles are therefore the elements of $\mathcal D=\{0,1\}^k$. Write
\[
 s_a^1(y)=\frac{dS_a(B_a,\cdot)}{dQ_Y}(y)
 \quad\text{and}\quad
 s_a^0(y)=\frac{dS_a(B_a^c,\cdot)}{dQ_Y}(y)
\]
for the densities of residual mass available from within and outside region $B_a$, respectively. Notice that $s_a^1+s_a^0=s_a$, $Q_Y$-almost everywhere.

The first question concerns the density of the measure $\Lambda^*_{aY}(B_a,\cdot)$, which records the matched residual mass associated with action $a$ originating from $B_a$. In terms of the source profile densities introduced in Section~\ref{sec:partitions}, this density is
\(
 \sum_{d:d_a=1}w_d.
\)
The second question concerns the density of the measure $\Lambda^*(\prod_a B_a,\cdot)$, which records the amount of residual mass jointly matched across all actions from their respective regions. This density is $w_{(1,\ldots,1)}$.

Both quantities are linear functions of the source profile densities. Consequently, Corollary~\ref{cor:profiles} provides sharp bounds on them. The following result establishes that, for these particular quantities, the bounds admit simple analytical expressions.

\begin{corollary}[Marginal and joint source bounds]\label{cor:source}
For every optimal plan $\Lambda^*\in\mathcal O_K$ and $Q_Y$-almost every report, the density of $\Lambda^*_{aY}(B_a,\cdot)$ with respect to $Q_Y$ lies between
\begin{equation}\label{eq:marginalbounds}
 \ell_a=[g-s_a^0]_+,
 \qquad
 u_a=\min\{g,s_a^1\}.
\end{equation}
Similarly, the density of $\Lambda^*(\prod_a B_a,\cdot)$ with respect to $Q_Y$ lies between
\begin{equation}\label{eq:jointbounds}
 \ell_{\cap}=\left[g-\sum_{a\in\Ac}s_a^0\right]_+,
 \qquad
 u_{\cap}=\min\{g,s_1^1,\ldots,s_k^1\}.
\end{equation}
For each of these marginal and joint source contributions, its lower and upper bounds are attained $Q_Y$-almost everywhere by optimal partial transport plans. Consequently, integrating the corresponding bounds over any measurable set of reported observations gives sharp bounds on the amount of residual mass associated with that contribution.
\end{corollary}

The proof of Corollary~\ref{cor:source} is given in Appendix~\ref{supp-sup:cor:source}.

The expressions in \eqref{eq:marginalbounds} have a simple interpretation. Consider first the lower bound $\ell_a$. Because the total density of residual mass that must be matched is $g$, and at most $s_a^0$ can originate from outside $B_a$, any shortfall in the latter quantity must be supplied by residual mass originating from $B_a$. Thus, $\ell_a$ measures the minimum contribution required from this region. The upper bound $u_a$, in contrast, is determined by both the residual mass available from within $B_a$ and the total residual mass to be matched.

When do these bounds coincide? Using $s_a=s_a^1+s_a^0$, the width of the interval in \eqref{eq:marginalbounds} can be expressed as
\begin{equation}\label{eq:width}
 u_a-\ell_a=\min\{g,s_a^1\}-\max\{0,g-s_a^0\}=\min\{g,s_a^1,s_a^0,s_a-g\}.
\end{equation}
Because all four quantities in the last expression are nonnegative, the bounds coincide precisely when at least one of them is zero. In particular, they coincide if there is no residual mass to be matched, if all the available residual mass associated with action $a$ originates from within or outside $B_a$, or if action $a$ is limiting at the report. In the last case, the equality of the bounds also follows from \eqref{eq:exhaust}, which establishes that an optimal plan must use all the residual mass available from a limiting action.

More generally, for a measurable set of reported observations $C\subseteq\Y$, the amount of matched residual mass associated with action $a$ originating from $B_a$ is uniquely determined across optimal plans if and only if $u_a-\ell_a=0$ for $Q_Y$-almost every report in $C$.

The joint bounds in \eqref{eq:jointbounds} have a different interpretation. Rather than describing the contributions associated with individual actions separately, they describe how much residual mass can be jointly matched across all actions from their respective specified regions. The lower bound measures the amount that must be jointly matched from these regions because the total available residual mass originating from outside them is insufficient to account for all the matched mass. The upper bound is limited by the available residual mass from each specified region and by the total mass to be matched.

Although each of the bounds in Corollary~\ref{cor:source} is sharp, the optimal plans attaining the bounds for different source contributions need not coincide. Thus, the marginal and joint bounds characterize the attainable values of the specified contributions separately, rather than asserting that all their endpoints can be attained simultaneously.

This analysis resembles partial identification in that it characterizes the range of values of a quantity over a collection of admissible objects. Here, however, there need not be a distinguished unknown true matching plan. The bounds instead describe which features of the origins of newly matched residual mass are invariant across optimal plans and the extent to which other features can vary.

\section{Decision preservation and successive processing}\label{sec:preserve}

In the terminology of \citet{degroot1962}, information is $V_0-V_{\calE}$, where $V_0$ is minimum Bayes risk without observations. Its decrease under processing is $\Xi_K(\Y)$, with the conditional regret representation in \eqref{eq:condreg}. When does processing create no common residual mass? The following proposition characterizes when the report permits selection of an original optimal action.

\begin{proposition}[Decision preservation]\label{prop:preserve}
 Let $A^*(x)=\arg\min_a m_a(x)$ be the set of original optimal actions. Denote the joint prior predictive law by $J(dx,dy)=Q_X(dx)K(dy\mid x)$. The following are equivalent: $V_{\calF}=V_{\calE}$; $\Xi_K=0$; and there exists a measurable decision rule $\delta:\Y\to\Ac$ such that
\begin{equation}\label{eq:preserve}
\delta(Y)\in A^*(X)\qquad J\text{-almost surely}.
\end{equation}
Equivalently, for $Q_Y$-almost every $y$, the original observations conditionally compatible with $y$ have at least one common optimal action, up to conditional null sets.
\end{proposition}

\begin{proof}
For each action $a$, let
\[
r_a(x)=m_a(x)-\min_{b\in\Ac}m_b(x)
\]
denote its nonnegative conditional regret.
Since $J$ is the $(X,Y)$-marginal of
$\mathbb P_{\Pi,K}$, equation
\eqref{eq:condreg} gives
\[
s_a(y)=\EE_J[r_a(X)\mid Y=y],
\qquad Q_Y\text{-a.e.}
\]
By \eqref{eq:xires}, the density of
$\Xi_K$ with respect to $Q_Y$ is
$\min_{a\in\Ac}s_a$. Consequently,
$\Xi_K=0$ if and only if
\[
\min_{a\in\Ac}s_a(y)=0
\qquad Q_Y\text{-a.e.}
\]

Since $\Ac$ is finite, a measurable
decision rule $\delta$ can be constructed
by selecting an action minimizing $s_a(y)$,
breaking ties by the smallest index.
For this rule,
\[
\EE_J[r_{\delta(Y)}(X)\mid Y]
=
\min_{a\in\Ac}s_a(Y)=0
\qquad J\text{-a.s.}
\]
Because conditional regrets are
nonnegative, this implies
$r_{\delta(Y)}(X)=0$ $J$-almost surely,
or equivalently,
$\delta(Y)\in A^*(X)$ $J$-almost surely.

Conversely, if a measurable rule
$\delta$ satisfies \eqref{eq:preserve},
then $r_{\delta(Y)}(X)=0$
$J$-almost surely. Taking conditional
expectations given $Y$ shows that
$s_{\delta(y)}(y)=0$ for $Q_Y$-almost
every $y$, and hence $\Xi_K=0$.
Finally, the equivalence with
$V_{\calF}=V_{\calE}$ follows from
\eqref{eq:mainvalue}.
\end{proof}

Thus, preserving minimum Bayes risk does not
require the reported observation to determine
the original observation. It suffices that,
for $Q_Y$-almost every report $y$, there
exists an action that is optimal at almost
every original observation conditional on
that report. When this condition fails,
processing creates positive simultaneous
overlap among the transformed residual
loss measures, increasing the minimum
Bayes risk. Consequently, a transformation
may be strictly less informative in
Blackwell's ordering while preserving
the minimum Bayes risk for a particular
decision problem.

Preserving an optimal action under data
processing is a weaker requirement than
sufficiency of the processing kernel $K$
for the experiment $\calE$. The latter
requires that the original experiment
can be reconstructed from the processed
experiment through a Markov kernel,
and hence preserves minimum Bayes risk
for every prior and loss function.
Proposition~\ref{prop:preserve}, however,
requires only that the processed observation
permit the selection of an action that was
optimal under the original observation,
for the decision problem at hand.

A second consequence concerns successive data
processing. An observation may first be summarized
and then perturbed by noise, with each transformation
potentially creating additional common mass among
the residual loss measures. The measure-valued
formulation allows the contributions of the two
stages to be distinguished.

Suppose the original observation is processed
first by $K_1:\X\rightsquigarrow\Y$ and then
by $K_2:\Y\rightsquigarrow\Z$. Write
$\boldsymbol\nu=(\nu_1,\ldots,\nu_k)$ for the
original action-specific loss measures and
$\boldsymbol\nu K_1
=(\nu_1K_1,\ldots,\nu_kK_1)$ for their images
after the first transformation. I use
$\Xi_{K_2}(\boldsymbol\nu K_1)$ to denote
the measure in \eqref{eq:xi} formed from
these first-stage images.

Let
\(
\gamma_1=\bigwedge_{a\in\Ac}(\nu_aK_1)
\)
be their greatest common submeasure.
Adding and subtracting $\gamma_1K_2$
gives
\begin{equation}\label{eq:chain}
\begin{aligned}
\Xi_{K_1K_2}(\boldsymbol\nu)
&=\bigwedge_{a\in\Ac}(\nu_aK_1K_2)
  -\gamma^*K_1K_2\\
&=\left[
  \bigwedge_{a\in\Ac}(\nu_aK_1K_2)
  -\gamma_1K_2
  \right]+
  \left[
  \gamma_1K_2-\gamma^*K_1K_2
  \right]\\
&=\Xi_{K_2}(\boldsymbol\nu K_1)
  +\Xi_{K_1}(\boldsymbol\nu)K_2.
\end{aligned}
\end{equation}
Both terms are nonnegative measures on $\Z$.
The first represents the additional common
residual mass created by the second
transformation. The second represents
the common residual mass created at the
first stage and subsequently carried through
$K_2$.

Taking total masses yields the sum of
the increases in minimum Bayes risk
at the two stages. More importantly,
\eqref{eq:chain} describes how the
distribution of newly matched residual
mass over the reported observation space
evolves through successive processing.

\section{The decision-relevant information in additional statistics}\label{sec:refinement}
The preservation result concerns whether the reported observation is sufficient for selecting an original optimal action in the given decision problem. Suppose that it is not, but that an additional statistic of the original observation can be retained. What does the structure of the optimal residual matches tell us about the reduction in minimum Bayes risk that this statistic provides?

Let $T:\X\to\Z$ be measurable, where $\Z$ is a standard Borel space. Denote by $K^T$ the kernel from $\X$ to $\Y\times\Z$ that generates the pair $(Y,T(X))$, so that
\[
 K^T(dy,dz\mid x)=K(dy\mid x)\delta_{T(x)}(dz).
\]
Write $p(y,z)=y$ for projection onto the original report and let $\eta_T=\Xi_{K^T}\circ p^{-1}$ be the report marginal of the residual matching measure after retaining $T$. Because $K$ is obtained from $K^T$ by forgetting $T$, the successive-processing identity \eqref{eq:chain} implies $\eta_T\leq\Xi_K$. Define the nonnegative measure $G_T=\Xi_K-\eta_T$ on $\Y$. Its total mass is $V_{\calE K}-V_{\calE K^T}$, the reduction in minimum Bayes risk from retaining $T$ alongside $Y$.

A match under $K$ remains compatible with a common augmented report if its original observations all have the same value of $T$. Let
\[
 A_T=\{(x_1,\ldots,x_k,y):T(x_1)=\cdots=T(x_k)\}.
\]
The set is measurable because $\Z$ is standard Borel. For $\Lambda\in\mathcal O_K$, the measure $C\mapsto\Lambda(A_T^c\cap(\X^k\times C))$ records the original residual matches separated by $T$ over reports in $C$. How is this measure related to $G_T$?

\begin{theorem}[Information recovered by an additional statistic]\label{thm:refinement}
For every $\Lambda\in\mathcal O_K$ and measurable $C\subseteq\Y$,
\begin{equation}\label{eq:recoverbound}
 \Lambda(A_T^c\cap(\X^k\times C))\geq G_T(C).
\end{equation}
There exists a single plan $\Lambda^T\in\mathcal O_K$ attaining equality in \eqref{eq:recoverbound} simultaneously for all measurable $C$. In particular,
\begin{equation}\label{eq:recover}
 V_{\calE K}-V_{\calE K^T}
 =\min_{\Lambda\in\mathcal O_K}\Lambda(A_T^c).
\end{equation}
Equivalently, $\Xi_{K^T}(\Y\times\Z)=\max_{\Lambda\in\mathcal O_K}\Lambda(A_T)$, with attainment.
\end{theorem}
The proof of Theorem~\ref{thm:refinement} is given
in Appendix~\ref{supp-sup:thm:refinement}. The argument proceeds in
two directions. First, consider an optimal plan
under $K$. Restricting the plan to $A_T$ gives
matches that remain feasible under $K^T$. Their
report marginal cannot exceed $\eta_T$, so the
mass separated by $T$ must be at least $G_T$ on
each measurable report region. Second, start
with an optimal plan under $K^T$ and drop the
additional component of the report. The resulting
plan is feasible under $K$, is concentrated on
$A_T$ and has report marginal $\eta_T$. The proof
shows that the unused residual measures have
sufficient mass at each report to complete this
plan to an optimal plan under $K$. The completed
plan preserves all the matches compatible with
$T$ carried over from the optimal plan under
$K^T$, and therefore attains the lower bound in
\eqref{eq:recoverbound} simultaneously for all
measurable report regions.

Theorem~\ref{thm:refinement} reveals why the
collection of optimal plans characterized in
Section~\ref{sec:structure}, rather than any
particular optimal plan, matters for understanding
the informational value of an additional statistic.
Retaining $T$ may distinguish the original
observations contributing to a particular residual
match, thereby making that match infeasible under
the augmented reporting mechanism. However, it
may still be possible to match the corresponding
amount of residual mass using other original
observations that remain indistinguishable.
The reduction in minimum Bayes risk is therefore
not determined by the mass of matches separated
in a particular plan. Rather, an additional
statistic recovers decision-relevant information
precisely to the extent that the residual matches
it separates cannot be replaced by other matches
compatible with a common augmented report.
This explains the minimum over optimal plans
in \eqref{eq:recover}. Moreover,
\eqref{eq:recoverbound} and its simultaneous
attainment show that this interpretation applies
to every measurable region of the report space
using a single optimal plan.
When $T$ has finite range, this result is directly related to Section~\ref{sec:partitions}. Let $B^j=\{x:T(x)=j\}$ for $j=1,\ldots,n$, using this same partition for every action. The density of the report marginal $\eta_T$ is
\begin{equation}\label{eq:finitegain}
 \frac{d\eta_T}{dQ_Y}(y)=\sum_{j=1}^n\min_{a\in\Ac}s_{aj}(y),
 \qquad \frac{dG_T}{dQ_Y}(y)=g(y)-\sum_{j=1}^n\min_{a\in\Ac}s_{aj}(y).
\end{equation}
Indeed, under the augmented report each partition element has its own common residual mass. Formula \eqref{eq:finitegain} follows by taking the common submeasure of the finite collection of action-specific measures on $\Y\times\{1,\ldots,n\}$. Equivalently, the maximum over $\mathcal W(y)$ of $\sum_j w_{(j,\ldots,j)}$ equals $\sum_j\min_a s_{aj}(y)$. To see attainability directly, assign the mass $\min_a s_{aj}(y)$ to each constant profile $(j,\ldots,j)$. Each action then has unused capacity at least the remaining mass $g(y)-\sum_j\min_a s_{aj}(y)$. Selecting this amount from each unused row and taking the normalized product completes the allocation to a feasible maximal match. Corollary~\ref{cor:profiles} then gives the same sharp bound. Thus the gain from retaining a finite-valued statistic is an explicit instance of the source-profile bounds, with score one for nonconstant profiles and zero otherwise.

Two limiting cases clarify the interpretation. If $T$ is a measurable function of the report almost surely under $J$, then retaining it cannot improve the Bayes risk, and an optimal plan exists that is concentrated on $A_T$. If the augmented report permits the selection of an original optimal action almost surely, Proposition~\ref{prop:preserve} gives $\eta_T=0$; every original optimal plan is then concentrated on $A_T^c$. In the motivating experiment in Section~\ref{sec:motivation}, these cases account for the different values of the same binary statistic under the two original summaries. Neither requires that the augmented observation be sufficient for the experiment across all decision problems.

The conclusion also accommodates imperfect additional signals. Suppose $Z'$ is generated jointly with $Y$ from $X$ through a parameter-independent kernel. The enlarged original observation $(X,Z')$ has the same minimum Bayes risk as $X$, because $Z'$ is conditionally independent of the parameter given $X$. On this enlarged observation space, a conditional kernel for $Y$ given $(X,Z')$ exists by the standard Borel assumption. Retaining $Z'$ is now a deterministic refinement by the projection onto its second component. Theorem~\ref{thm:refinement} applies to the enlarged experiment, with its own optimal matching plans. This construction does not identify those plans with the plans on the original $\X^k\times\Y$; it is a way to analyze a specified noisy signal without changing the full-information benchmark.

\section{Optimal-action sets and ordered convex decisions}
\label{sec:conflicts}

The refinement result connects information recovery to
the distinctions between original observations that
can be made by retaining an additional statistic.
Which distinctions between original observations are
relevant to preserving minimum Bayes risk? Let
\(
 A^*(x)=\arg\min_{a\in\Ac}m_a(x)
\)
denote the nonempty set of optimal actions given the
original observation $x$. By
Proposition~\ref{prop:preserve}, a reporting mechanism
preserves minimum Bayes risk if and only if, for
almost every report, there exists an action that is
optimal at almost every original observation
conditionally compatible with that report. Thus,
the sets of optimal actions associated with these
original observations need not coincide; it suffices
that they have a common element, up to conditional
null sets. In particular, when the original optimal
action is unique, preserving minimum Bayes risk
requires that this action can be recovered from the
report.

How is the absence of a common optimal action
reflected in the partial-matching representation?
Consider any feasible lifted partial transport plan
$\Lambda$. Recall that
\(
 r_a(x)=m_a(x)-\min_{b\in\Ac}m_b(x),
 \; R_a=r_aQ_X.
\)
Because the residual loss associated with action $a$
vanishes at original observations for which $a$ is
optimal, the residual measure $R_a$ assigns zero
mass to the set $\{x:a\in A^*(x)\}$. Moreover, the
$x_a$-marginal of $\Lambda$ is dominated by $R_a$.
Consequently,
\(
 \Lambda\bigl(
 \{(x_1,\ldots,x_k,y):a\in A^*(x_a)\}
 \bigr)=0
\)
for every $a\in\Ac$. Since the action set is finite,
it follows that, for $\Lambda$-almost every tuple,
\(
 a\notin A^*(x_a)
 \qquad\text{for every }a\in\Ac.
\)
In particular,
\(
 \bigcap_{a\in\Ac}A^*(x_a)=\varnothing.
\)
Indeed, if an action $b$ belonged to this intersection,
then it would belong to $A^*(x_b)$, contradicting
the preceding property. Thus, the original
observations contributing to a positive residual
match have no action that is optimal at all of them.

The absence of a common optimal action raises a
further question. Is it sufficient to consider two
original observations at a time, or is it necessary
to consider a larger collection of original
observations to obtain an empty intersection of
their optimal-action sets?

To address this question, partition $\X$ into the
measurable sets
\(
 B^A=\{x\in\X:A^*(x)=A\},
 \; \varnothing\ne A\subseteq\Ac.
\)
The corresponding residual capacities in
\eqref{eq:polytope} satisfy $s_{aA}=0$ whenever
$a\in A$, almost everywhere, because the residual
loss associated with action $a$ vanishes on $B^A$
in this case.

For a source profile $(A_1,\ldots,A_k)$ having
an empty intersection, define
\begin{equation}\label{eq:order}
 \kappa(A_1,\ldots,A_k)
 =
 \min\left\{
 |I|:I\subseteq\Ac,\ 
 \bigcap_{i\in I}A_i=\varnothing
 \right\}.
\end{equation}
The quantity $\kappa$ is the smallest number of
optimal-action sets in the profile whose
intersection is empty. Since each $A_i$ is
nonempty, $2\leq\kappa\leq k$. For completeness,
set $\kappa=k+1$ on profiles having a nonempty
intersection; such profiles receive zero mass
under every feasible lifted partial transport plan.

Corollary~\ref{cor:profiles} provides sharp bounds
on the matched residual mass associated with any
specified values of $\kappa$. If the original
optimal actions are unique, the optimal-action
sets are singletons. Hence, whenever their
intersection is empty, at least two of these
singletons must be disjoint, so that $\kappa=2$
for almost every tuple under a feasible plan.

With ties, however, pairwise nonempty intersections need not imply a nonempty joint intersection.

To illustrate the statistical significance of this
distinction, suppose that three equally probable
states are revealed by $X$ and that the loss of
action $a$ in state $i$ is one if $a=i$ and zero
otherwise. The optimal-action sets associated
with the three states are therefore $\{2,3\}$,
$\{1,3\}$ and $\{1,2\}$, respectively. A reporting
mechanism that pools any two states while
distinguishing the remaining state preserves
minimum Bayes risk, because the two pooled
states have a common optimal action. In
contrast, a reporting mechanism that pools
all three states increases minimum Bayes risk
by $1/3$, because there is no action that is
optimal in all three states.

For the latter reporting mechanism, the residual
measure associated with each action is concentrated
on a different original observation. The unique
source profile receiving positive matched mass
has $\kappa=3$. This example demonstrates that
pairwise nonempty intersections of optimal-action
sets are not, in general, sufficient to establish
that pooling a collection of original observations
preserves minimum Bayes risk. This conclusion
concerns the structure of the decision problem,
rather than the number of bits or the acquisition
cost of a statistic required to preserve minimum
Bayes risk. Appendix~\ref{supp-sec:example} examines successive
processing in an equivalent three-state example.

Are there restrictions on the structure of
the decision problem under which pairwise
intersections are sufficient to determine whether
a collection of optimal-action sets has a
nonempty intersection? The following subsection
shows that an ordering of the actions, together
with convexity of the conditional expected losses,
provides such a structure. Moreover, these
restrictions permit a decomposition of the
measure of information loss into binary
matching problems.

\subsection{Ordered convex decisions: a binary construction}
\label{sec:ordered}

Although the absence of a common optimal action
may generally involve more than two original
observations, an ordering of the actions, together
with convexity of the conditional expected losses,
can simplify the structure of the residual
matching problem. In particular, under what
conditions is it possible to account for all
the newly matched residual mass through matches
involving only two original observations?

To answer this question, relabel the finite
action set as $a_0<\cdots<a_n$, with $n=k-1$,
and let $m_i(x)$ denote the conditional expected
loss associated with action $a_i$. Define
\(
 d_j(x)=m_{j+1}(x)-m_j(x),
 \; j=0,\ldots,n-1,
\)
and suppose that the slopes
\(
 \frac{d_j(x)}{a_{j+1}-a_j}
\)
are nondecreasing in $j$ for $Q_X$-almost
every $x$. In particular, this condition holds
if the conditional expected loss is convex in
the ordered action quantities.

For each threshold $j$, define the two residual
measures
\(
 R_j^+=(d_j)_+Q_X,\;
 R_j^-=(-d_j)_+Q_X.
\)
These measures account for the opposing residual
losses associated with selecting an action above
or below the threshold, as determined by the
difference in conditional expected losses between
the successive actions $a_j$ and $a_{j+1}$.
Write
\(
 \Xi_{K,j}=(R_j^+K)\wedge(R_j^-K)
\)
for the greatest common submeasure of their
images under the reporting mechanism $K$.

\begin{theorem}[Ordered convex residual matching]
\label{thm:ordered}
Under the slope condition above, for every
reporting kernel $K$,
\begin{equation}\label{eq:thresholddecomp}
 \Xi_K=\sum_{j=0}^{n-1}\Xi_{K,j}.
\end{equation}
Moreover, there exists an optimal lifted plan
concentrated on tuples with at most two distinct
original observations. For every feasible lifted
plan $\Lambda$, at $\Lambda$-almost every tuple
there exist distinct indices
$i,j\in\{0,\ldots,n\}$ such that
\(
 A^*(x_i)\cap A^*(x_j)=\varnothing.
\)
Equivalently, $\kappa=2$ almost everywhere with
respect to every feasible lifted plan of positive
mass.
\end{theorem}

The proof is given in
Appendix~\ref{supp-app:ordered}. The ordered action
structure allows the conditional residual losses
to be decomposed into the losses associated with
selecting actions on either side of each
successive action threshold. Because convexity
is preserved by conditional averaging, there
exists an action based on the reported observation
that minimizes the expected residual loss at all
thresholds simultaneously. Each binary residual
match can then be used to construct a match
across all actions by assigning the two original
observations to actions on opposite sides of
the corresponding threshold.

The last conclusion of the theorem follows
from the fact that, under the slope condition,
each set of original optimal actions is an
interval in the ordered action set. For a finite
collection of such intervals, an empty
intersection implies that the largest lower
endpoint exceeds the smallest upper endpoint.
The two intervals associated with these endpoints
are therefore disjoint. Consequently, although
a feasible lifted plan may match residual mass
from more than two distinct original observations,
the absence of a common optimal action can
always be established by considering two of
these observations.

\section{Illustrations}\label{sec:illustrations}

\subsection{Gaussian classification with heterogeneous covariance matrices}
\label{sec:gaussian}

To illustrate the source bounds and the value of additional statistics in a continuous observation space, consider classification into three equally probable classes under zero--one loss, $L(i,a)=\one\{i\ne a\}$. Write the observation as $X=(Z,W)$ and suppose that the class-conditional distributions are
\begin{equation}\label{eq:gaussmodel}
\begin{gathered}
 P_i=N_2\!\left(\begin{pmatrix}\mu_i\\0\end{pmatrix},
 \begin{pmatrix}1&0\\0&\sigma_i^2\end{pmatrix}\right),\\
 (\mu_1,\mu_2,\mu_3)=(-1,0,1),\qquad
 (\sigma_1,\sigma_2,\sigma_3)=(1,1,\sigma),
\end{gathered}
\end{equation}
where $\sigma>1$. A statistician imposing a common covariance matrix and using the population pooled within-class covariance obtains the linear discriminant rule based on $Z$ alone: choose class 1 if $z<-1/2$, class 2 if $-1/2<z<1/2$, and class 3 if $z>1/2$ (ties are immaterial). Indeed, the pooled covariance is diagonal and the class means differ only in their first coordinate. This is also the true Bayes rule given $Z$, since the class-conditional distributions of $Z$ are univariate normal with a common variance. Thus, in this example the loss from covariance misspecification can be attributed entirely to the reduction of $X$ to $Z$. This need not be the case in general.

To apply the partial-matching representation developed in Section~\ref{sec:matching}, I first identify the loss-weighted measures and their greatest common submeasure. Under zero--one loss, write $\eta_i=\pi_iP_i$, where $\pi_i$ denotes the prior probability of class $i$, and let $\eta=\sum_i\eta_i$. The loss-weighted measure associated with action $a$ is then $\nu_a=\eta-\eta_a$.

Let $\beta=\bigvee_i\eta_i$, where the join denotes the least measure dominating all the class measures. Since $\nu_a=\eta-\eta_a$, their greatest common submeasure is $\gamma^*=\eta-\beta$. Consequently, by Proposition~\ref{prop:bayes}, the minimum Bayes risk is
\(
 V_{\calE}=\gamma^*(\X)=1-\beta(\X).
\)
The residual measures are given by $R_a=\nu_a-\gamma^*=\beta-\eta_a$. Applying Theorem~\ref{thm:main} to these measures yields
\(
 \Xi_K=\bigwedge_a(R_aK)=\beta K-\bigvee_i(\eta_iK).
\)
Thus, in a classification problem under zero--one loss, the measure of newly matched residual mass is the difference between transforming the upper envelope of the class measures and taking the upper envelope of their transformed measures. This relates the residual construction to the domination geometry of the generalized barycenter formulations discussed in Section~\ref{sec:intro}, without changing the common-channel restriction.

Let $\varphi$ and $\Phi$ denote the standard normal density and distribution function, and let $\varphi_\sigma(w)=\sigma^{-1}\varphi(w/\sigma)$. Write $p_i(z,w)$ for the class-conditional densities in \eqref{eq:gaussmodel}. The original loss measures have densities $\frac13\sum_{i\ne a}p_i$ with respect to Lebesgue measure. Subtracting the greatest common density gives
\begin{equation}\label{eq:gaussresidual}
 \frac{dR_a}{d\mathrm{Leb}_2}(z,w)
 =\frac13\left(\max_i p_i(z,w)-p_a(z,w)\right).
\end{equation}
Here and below, density notation refers to Lebesgue measure on the relevant Euclidean space. The deterministic kernel $K$ reports $Z$. By Theorem~\ref{thm:main}, the greatest common transformed residual measure has density
\begin{equation}\label{eq:gaussxi}
 g_{\mathrm{Leb}}(z)=\frac13\left\{
 \int_{\mathbb R}\max_i p_i(z,w)\dd w
 -\max_i\varphi(z-\mu_i)\right\}.
\end{equation}
The integral of $g_{\mathrm{Leb}}$ is the loss in classification accuracy caused by discarding $W$. More particularly, $g_{\mathrm{Leb}}(z)\dd z$ describes the portion of that loss associated with reports in an infinitesimal neighborhood of $z$. The limiting action at a report $z$ is precisely the class selected by the linear discriminant rule.

For this model, the density in \eqref{eq:gaussxi} can be evaluated without multidimensional numerical integration. Set $b(z)=\max\{\varphi(z+1),\varphi(z)\}$, $c(z)=\varphi(z-1)$, and
\(
 h(z)=\left(
 \frac{2[\log\{\sigma b(z)/c(z)\}]_+}
 {1-\sigma^{-2}}
 \right)^{1/2},
 \; [u]_+=\max(u,0).
\)
The full-data classifier selects class 3 whenever $|w|>h(z)$ (almost everywhere), and otherwise selects the better of classes 1 and 2. In particular,
\begin{equation}\label{eq:gaussg}
 g_{\mathrm{Leb}}(z)=\frac{
 b(z)\{2\Phi(h(z))-1\}
 +2c(z)\{1-\Phi(h(z)/\sigma)\}
 -\max\{b(z),c(z)\}}{3}.
\end{equation}
The formula follows by integrating the larger of $b(z)\varphi(w)$ and $c(z)\varphi_\sigma(w)$. The resulting density provides a local description of information loss in the sense of Theorem~\ref{thm:main}.

For $z<1/2+\log\sigma$, the conditional distribution of the discarded coordinate $W$ assigns positive probability to regions associated with different original optimal classes. There is therefore no action that is optimal at almost every original observation conditionally compatible with such a report. By the characterization underlying Proposition~\ref{prop:preserve}, $g_{\mathrm{Leb}}(z)>0$ at these reports. In contrast, for $z\geq1/2+\log\sigma$, class 3 is optimal for almost every $w$. Hence $g_{\mathrm{Leb}}(z)=0$. Thus, even though the coordinate $W$ is discarded at every report, Theorem~\ref{thm:main} and Proposition~\ref{prop:preserve} together explain why the resulting decision-relevant information loss is localized.

\begin{table}[htbp]
\centering
\caption{Population classification risks under the model
\eqref{eq:gaussmodel}. The processed risk is constant because
the marginal distributions of $Z$ do not depend on $\sigma$.
Entries are obtained by one-dimensional numerical integration
of \eqref{eq:gaussg}.}
\label{tab:gauss}
\begin{tabular}{cccc}
\hline
$\sigma$ & Full-data risk & Processed risk & Newly matched mass \\
\hline
1   & 0.41138 & 0.41138 & 0 \\
1.5 & 0.39659 & 0.41138 & 0.01480 \\
2   & 0.37666 & 0.41138 & 0.03473 \\
3   & 0.34488 & 0.41138 & 0.06651 \\
\hline
\end{tabular}
\end{table}

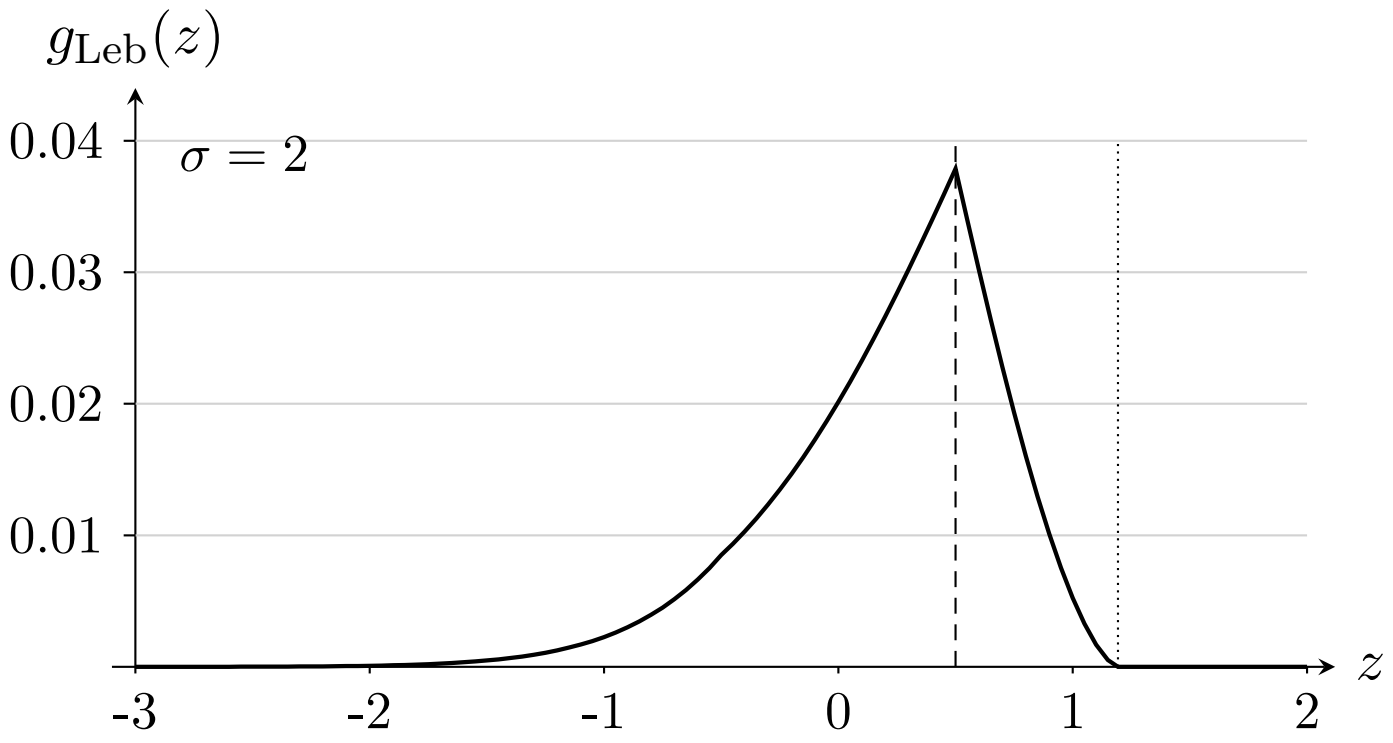
\begin{figure}[htbp]
\centering
\begin{tikzpicture}[x=1.55cm,y=87cm,>=stealth]
\draw[->] (-3.1,0)--(2.12,0) node[right] {$z$};
\draw[->] (-3,0)--(-3,.044)
 node[above] {$g_{\mathrm{Leb}}(z)$};
\foreach \x in {-3,-2,-1,0,1,2}
 {\draw (\x,0)--(\x,-.0005) node[below] {\small\x};}
\foreach \y/\lab in {.01/0.01,.02/0.02,.03/0.03,.04/0.04}
 {
 \draw[gray!35] (-3,\y)--(2,\y);
 \draw (-3,\y)--(-3.05,\y) node[left] {\small\lab};
 }
\draw[densely dashed] (.5,0)--(.5,.040);
\draw[densely dotted] (1.193147,0)--(1.193147,.040);
\draw[thick] plot coordinates {
(-3.000000,0.0000011)
(-2.950000,0.0000014)
(-2.900000,0.0000018)
(-2.850000,0.0000023)
(-2.800000,0.0000028)
(-2.750000,0.0000036)
(-2.700000,0.0000045)
(-2.650000,0.0000056)
(-2.600000,0.0000070)
(-2.550000,0.0000087)
(-2.500000,0.0000107)
(-2.450000,0.0000133)
(-2.400000,0.0000164)
(-2.350000,0.0000202)
(-2.300000,0.0000248)
(-2.250000,0.0000304)
(-2.200000,0.0000372)
(-2.150000,0.0000453)
(-2.100000,0.0000552)
(-2.050000,0.0000670)
(-2.000000,0.0000811)
(-1.950000,0.0000979)
(-1.900000,0.0001180)
(-1.850000,0.0001419)
(-1.800000,0.0001702)
(-1.750000,0.0002036)
(-1.700000,0.0002431)
(-1.650000,0.0002895)
(-1.600000,0.0003439)
(-1.550000,0.0004076)
(-1.500000,0.0004819)
(-1.450000,0.0005685)
(-1.400000,0.0006691)
(-1.350000,0.0007856)
(-1.300000,0.0009202)
(-1.250000,0.0010754)
(-1.200000,0.0012539)
(-1.150000,0.0014587)
(-1.100000,0.0016929)
(-1.050000,0.0019604)
(-1.000000,0.0022648)
(-0.950000,0.0026107)
(-0.900000,0.0030026)
(-0.850000,0.0034456)
(-0.800000,0.0039451)
(-0.750000,0.0045072)
(-0.700000,0.0051380)
(-0.650000,0.0058444)
(-0.600000,0.0066337)
(-0.550000,0.0075136)
(-0.500000,0.0084925)
(-0.450000,0.0093577)
(-0.400000,0.0102866)
(-0.350000,0.0112807)
(-0.300000,0.0123415)
(-0.250000,0.0134701)
(-0.200000,0.0146672)
(-0.150000,0.0159331)
(-0.100000,0.0172675)
(-0.050000,0.0186699)
(0.000000,0.0201391)
(0.050000,0.0216735)
(0.100000,0.0232707)
(0.150000,0.0249280)
(0.200000,0.0266421)
(0.250000,0.0284091)
(0.300000,0.0302246)
(0.350000,0.0320837)
(0.400000,0.0339812)
(0.450000,0.0359111)
(0.500000,0.0378675)
(0.550000,0.0339830)
(0.600000,0.0301522)
(0.650000,0.0264086)
(0.700000,0.0227845)
(0.750000,0.0193115)
(0.800000,0.0160198)
(0.850000,0.0129387)
(0.900000,0.0100961)
(0.950000,0.0075197)
(1.000000,0.0052373)
(1.050000,0.0032798)
(1.100000,0.0016859)
(1.150000,0.0005193)
(1.193147,0.0000000)
(1.200000,0.0000000)
(1.250000,0.0000000)
(1.300000,0.0000000)
(1.350000,0.0000000)
(1.400000,0.0000000)
(1.450000,0.0000000)
(1.500000,0.0000000)
(1.550000,0.0000000)
(1.600000,0.0000000)
(1.650000,0.0000000)
(1.700000,0.0000000)
(1.750000,0.0000000)
(1.800000,0.0000000)
(1.850000,0.0000000)
(1.900000,0.0000000)
(1.950000,0.0000000)
(2.000000,0.0000000)
};
\node[anchor=west,font=\small] at (-2.9,.039) {$\sigma=2$};
\end{tikzpicture}
\caption{Density of newly matched residual loss mass in the
Gaussian classification example ($\sigma=2$). The dashed line
marks the linear decision boundary $z=1/2$; the dotted line
marks $z=1/2+\log 2$, beyond which the discarded coordinate
does not change an optimal action. The integral of the curve
is $0.03473$ (up to rounding).}
\label{fig:gaussloss}
\end{figure}

The processed risk is $1-\{4\Phi(1/2)-1\}/3$. For the common-covariance benchmark $\sigma=1$, $Z$ preserves the minimum Bayes risk by Proposition~\ref{prop:preserve}. Table~\ref{tab:gauss} compares this risk with the full-data risk. For $\sigma=2$, for example, discarding $W$ costs about 3.47 percentage points in classification accuracy. Figure~\ref{fig:gaussloss} locates the residual matching responsible for this difference. The measure is largest near the boundary between classes 2 and 3, where evidence in the omitted coordinate can alter the preferred action. This is an interpretation of the measure $\Xi_K$, rather than simply a comparison of two classification error rates. The lifted plan in \eqref{eq:lift} further permits the contributions from the original observations to be represented jointly.

More generally, if a misspecified classifier $\delta_0$ is based on a statistic $T(X)$, its excess Bayes risk under the true model admits the decomposition
\begin{equation}\label{eq:misspecdecomp}
 r_{\calE}(\Pi,\delta_0\circ T)-V_{\calE}
 =
 \underbrace{V_{\cal EK}-V_{\calE}}_{\text{information loss}}
 +
 \underbrace{r_{\cal EK}(\Pi,\delta_0)-V_{\cal EK}}_{\text{decision loss}},
\end{equation}
where $K$ is the kernel induced by $T$. Both terms are nonnegative. The first is the newly matchable residual mass. The second is the additional loss from choosing an action that need not minimize the true conditional expected loss given the retained observation. In \eqref{eq:gaussmodel} the second term vanishes for the population linear discriminant rule. If the retained discriminant scores instead determine the full observation, the first term vanishes even though the second may be positive. The matching representation is concerned with the first term, not with arbitrary model misspecification.

\subsubsection*{Sources of matched residual mass}

Theorem~\ref{thm:main} identifies the amount of residual mass that becomes matchable at each report when $W$ is discarded. However, it does not uniquely identify the original observations contributing to that mass.

To investigate its origins, I apply the finite-partition reduction of Theorem~\ref{thm:partition}. In particular, consider the region
\(
 B_3=\{(z,w):|w|>h(z)\},
\)
where the full-data Bayes rule chooses class 3, up to ties. For each action, partition the original observation space into $B_3$ and $B_3^c$. Theorem~\ref{thm:partition} establishes that questions concerning the origins of the matched residual mass in these two regions can be studied through the corresponding conditional polytope.

For each action $a$, let $A_a(z)$ and $C_a(z)$ denote the available residual densities from $B_3$ and its complement, respectively, with respect to Lebesgue measure on the report space. Put $b_a(z)=\varphi(z-\mu_a)$ for $a=1,2$. From \eqref{eq:gaussresidual}, suppressing $z$ in the arguments,
\begin{align*}
 A_a
 &=\tfrac23\{c[1-\Phi(h/\sigma)]-b_a[1-\Phi(h)]\},
 \quad a=1,2,\\
 C_a
 &=\tfrac13(b-b_a)[2\Phi(h)-1],
 \quad a=1,2,\\
 A_3&=0,\qquad
 C_3=\tfrac13\{b[2\Phi(h)-1]-c[2\Phi(h/\sigma)-1]\}.
\end{align*}
Applying the sharp marginal source bounds in Corollary~\ref{cor:source}, the density of the matched residual mass associated with action $a$ originating from $B_3$ is bounded below and above, respectively, by
\(
 [g_{\mathrm{Leb}}-C_a]_+,
 \;
 \min\{g_{\mathrm{Leb}},A_a\}.
\)
The change of dominating measure is immaterial because the bounds in \eqref{eq:marginalbounds} are positively homogeneous in the densities.

These bounds reveal several features of the origins of the residual matches that are invariant across optimal plans. For the better of classes 1 and 2, $C_a=0$, so both bounds coincide with $g_{\mathrm{Leb}}$. Consequently, every optimal matching plan must obtain the entire matched contribution associated with this action from $B_3$. In contrast, $A_3=0$, so both bounds are zero for action 3, whose matched contribution must therefore originate entirely from outside $B_3$. The remaining action's source contribution may vary across optimal matching plans.

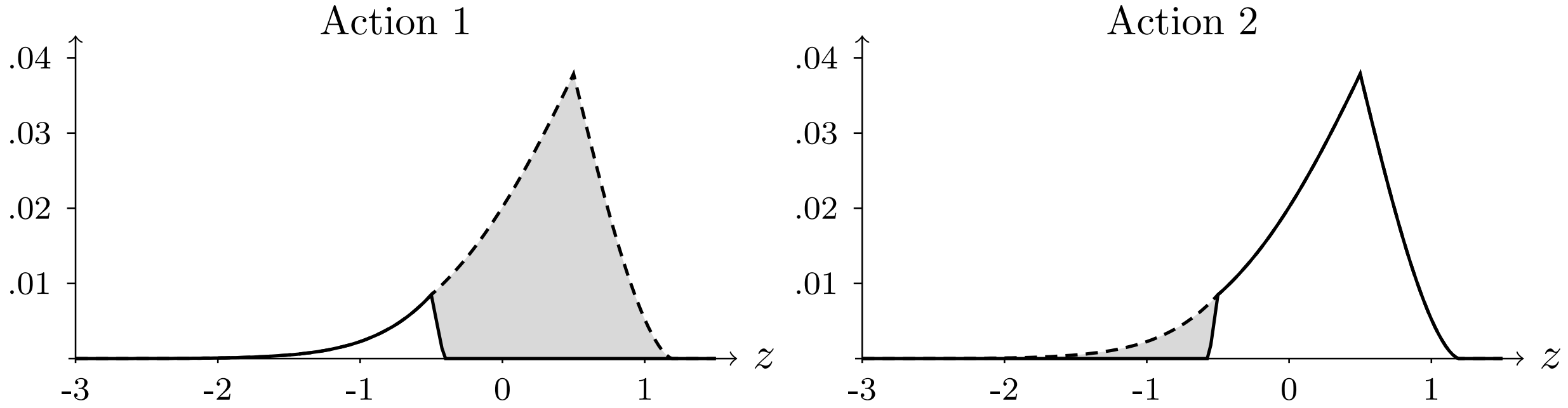
\begin{figure}[htbp]
\centering
\resizebox{\linewidth}{!}{%
\begin{tikzpicture}[x=1.23cm,y=65cm]


\def\gaussupper{}
\def\gausslowerA{}
\def\gausslowerB{}
\def\gausslowerArev{}
\def\gausslowerBrev{}

\foreach \z/\gu/\ga/\gb in {
-3/0.0000011/0.0000011/0,
-2.975/0.0000013/0.0000013/0,
-2.95/0.0000014/0.0000014/0,
-2.925/0.0000016/0.0000016/0,
-2.9/0.0000018/0.0000018/0,
-2.875/0.000002/0.000002/0,
-2.85/0.0000023/0.0000023/0,
-2.825/0.0000025/0.0000025/0,
-2.8/0.0000028/0.0000028/0,
-2.775/0.0000032/0.0000032/0,
-2.75/0.0000036/0.0000036/0,
-2.725/0.000004/0.000004/0,
-2.7/0.0000045/0.0000045/0,
-2.675/0.000005/0.000005/0,
-2.65/0.0000056/0.0000056/0,
-2.625/0.0000062/0.0000062/0,
-2.6/0.000007/0.000007/0,
-2.575/0.0000078/0.0000078/0,
-2.55/0.0000087/0.0000087/0,
-2.525/0.0000096/0.0000096/0,
-2.5/0.0000107/0.0000107/0,
-2.475/0.0000119/0.0000119/0,
-2.45/0.0000133/0.0000133/0,
-2.425/0.0000148/0.0000148/0,
-2.4/0.0000164/0.0000164/0,
-2.375/0.0000182/0.0000182/0,
-2.35/0.0000202/0.0000202/0,
-2.325/0.0000224/0.0000224/0,
-2.3/0.0000248/0.0000248/0,
-2.275/0.0000275/0.0000275/0,
-2.25/0.0000304/0.0000304/0,
-2.225/0.0000336/0.0000336/0,
-2.2/0.0000372/0.0000372/0,
-2.175/0.0000411/0.0000411/0,
-2.15/0.0000453/0.0000453/0,
-2.125/0.00005/0.00005/0,
-2.1/0.0000552/0.0000552/0,
-2.075/0.0000608/0.0000608/0,
-2.05/0.000067/0.000067/0,
-2.025/0.0000737/0.0000737/0,
-2/0.0000811/0.0000811/0,
-1.975/0.0000891/0.0000891/0,
-1.95/0.0000979/0.0000979/0,
-1.925/0.0001075/0.0001075/0,
-1.9/0.000118/0.000118/0,
-1.875/0.0001295/0.0001295/0,
-1.85/0.0001419/0.0001419/0,
-1.825/0.0001554/0.0001554/0,
-1.8/0.0001702/0.0001702/0,
-1.775/0.0001862/0.0001862/0,
-1.75/0.0002036/0.0002036/0,
-1.725/0.0002225/0.0002225/0,
-1.7/0.0002431/0.0002431/0,
-1.675/0.0002653/0.0002653/0,
-1.65/0.0002895/0.0002895/0,
-1.625/0.0003156/0.0003156/0,
-1.6/0.0003439/0.0003439/0,
-1.575/0.0003745/0.0003745/0,
-1.55/0.0004076/0.0004076/0,
-1.525/0.0004433/0.0004433/0,
-1.5/0.0004819/0.0004819/0,
-1.475/0.0005236/0.0005236/0,
-1.45/0.0005685/0.0005685/0,
-1.425/0.0006169/0.0006169/0,
-1.4/0.0006691/0.0006691/0,
-1.375/0.0007252/0.0007252/0,
-1.35/0.0007856/0.0007856/0,
-1.325/0.0008505/0.0008505/0,
-1.3/0.0009202/0.0009202/0,
-1.275/0.0009951/0.0009951/0,
-1.25/0.0010754/0.0010754/0,
-1.225/0.0011616/0.0011616/0,
-1.2/0.0012539/0.0012539/0,
-1.175/0.0013528/0.0013528/0,
-1.15/0.0014587/0.0014587/0,
-1.125/0.0015719/0.0015719/0,
-1.1/0.0016929/0.0016929/0,
-1.075/0.0018223/0.0018223/0,
-1.05/0.0019604/0.0019604/0,
-1.025/0.0021077/0.0021077/0,
-1/0.0022648/0.0022648/0,
-0.975/0.0024323/0.0024323/0,
-0.95/0.0026107/0.0026107/0,
-0.925/0.0028006/0.0028006/0,
-0.9/0.0030026/0.0030026/0,
-0.875/0.0032174/0.0032174/0,
-0.85/0.0034456/0.0034456/0,
-0.825/0.0036879/0.0036879/0,
-0.8/0.0039451/0.0039451/0,
-0.775/0.004218/0.004218/0,
-0.75/0.0045072/0.0045072/0,
-0.725/0.0048136/0.0048136/0,
-0.7/0.005138/0.005138/0,
-0.675/0.0054813/0.0054813/0,
-0.65/0.0058444/0.0058444/0,
-0.625/0.0062282/0.0062282/0,
-0.6/0.0066337/0.0066337/0,
-0.575/0.0070618/0.0070618/0,
-0.55/0.0075136/0.0075136/0.0018212,
-0.525/0.0079902/0.0079902/0.0051483,
-0.5/0.0084925/0.0084925/0.0084925,
-0.475/0.0089173/0.0060867/0.0089173,
-0.45/0.0093577/0.0037096/0.0093577,
-0.425/0.0098141/0.0013668/0.0098141,
-0.4/0.0102866/0/0.0102866,
-0.375/0.0107753/0/0.0107753,
-0.35/0.0112807/0/0.0112807,
-0.325/0.0118027/0/0.0118027,
-0.3/0.0123415/0/0.0123415,
-0.275/0.0128973/0/0.0128973,
-0.25/0.0134701/0/0.0134701,
-0.225/0.0140601/0/0.0140601,
-0.2/0.0146672/0/0.0146672,
-0.175/0.0152915/0/0.0152915,
-0.15/0.0159331/0/0.0159331,
-0.125/0.0165918/0/0.0165918,
-0.1/0.0172675/0/0.0172675,
-0.075/0.0179603/0/0.0179603,
-0.05/0.0186699/0/0.0186699,
-0.025/0.0193963/0/0.0193963,
0/0.0201391/0/0.0201391,
0.025/0.0208983/0/0.0208983,
0.05/0.0216735/0/0.0216735,
0.075/0.0224644/0/0.0224644,
0.1/0.0232707/0/0.0232707,
0.125/0.024092/0/0.024092,
0.15/0.024928/0/0.024928,
0.175/0.0257782/0/0.0257782,
0.2/0.0266421/0/0.0266421,
0.225/0.0275192/0/0.0275192,
0.25/0.0284091/0/0.0284091,
0.275/0.0293111/0/0.0293111,
0.3/0.0302246/0/0.0302246,
0.325/0.031149/0/0.031149,
0.35/0.0320837/0/0.0320837,
0.375/0.033028/0/0.033028,
0.4/0.0339812/0/0.0339812,
0.425/0.0349425/0/0.0349425,
0.45/0.0359111/0/0.0359111,
0.475/0.0368864/0/0.0368864,
0.5/0.0378675/0/0.0378675,
0.525/0.0359206/0/0.0359206,
0.55/0.033983/0/0.033983,
0.575/0.0320588/0/0.0320588,
0.6/0.0301522/0/0.0301522,
0.625/0.0282675/0/0.0282675,
0.65/0.0264086/0/0.0264086,
0.675/0.0245796/0/0.0245796,
0.7/0.0227845/0/0.0227845,
0.725/0.0210272/0/0.0210272,
0.75/0.0193115/0/0.0193115,
0.775/0.0176411/0/0.0176411,
0.8/0.0160198/0/0.0160198,
0.825/0.0144512/0/0.0144512,
0.85/0.0129387/0/0.0129387,
0.875/0.0114859/0/0.0114859,
0.9/0.0100961/0/0.0100961,
0.925/0.0087729/0/0.0087729,
0.95/0.0075197/0/0.0075197,
0.975/0.0063399/0/0.0063399,
1/0.0052373/0/0.0052373,
1.025/0.0042158/0/0.0042158,
1.05/0.0032798/0/0.0032798,
1.075/0.0024343/0/0.0024343,
1.1/0.0016859/0/0.0016859,
1.125/0.0010431/0/0.0010431,
1.15/0.0005193/0/0.0005193,
1.175/0.0001399/0/0.0001399,
1.193147/0/0/0,
1.2/0/0/0,
1.225/0/0/0,
1.25/0/0/0,
1.275/0/0/0,
1.3/0/0/0,
1.325/0/0/0,
1.35/0/0/0,
1.375/0/0/0,
1.4/0/0/0,
1.425/0/0/0,
1.45/0/0/0,
1.475/0/0/0,
1.5/0/0/0
}{
 \xdef\gaussupper{\gaussupper (\z,\gu)}
 \xdef\gausslowerA{\gausslowerA (\z,\ga)}
 \xdef\gausslowerB{\gausslowerB (\z,\gb)}
 \xdef\gausslowerArev{(\z,\ga) \gausslowerArev}
 \xdef\gausslowerBrev{(\z,\gb) \gausslowerBrev}
}

\begin{scope}[xshift=0.0cm]
\fill[gray!30] plot coordinates {\gaussupper}
 -- plot coordinates {\gausslowerArev} -- cycle;
\draw[densely dashed,thick] plot coordinates {\gaussupper};
\draw[thick] plot coordinates {\gausslowerA};
\draw[->] (-3.05,0)--(1.65,0) node[right] {$z$};
\draw[->] (-3,0)--(-3,.043);
\foreach \x in {-3,-2,-1,0,1}
 {\draw (\x,0)--(\x,-.0006)
 node[below,font=\scriptsize] {\x};}
\foreach \y/\lab in {.01/.01,.02/.02,.03/.03,.04/.04}
 {\draw (-3,\y)--(-3.06,\y)
 node[left,font=\scriptsize] {\lab};}
\node[font=\small] at (-.75,.045) {Action 1};
\end{scope}

\begin{scope}[xshift=6.8cm]
\fill[gray!30] plot coordinates {\gaussupper}
 -- plot coordinates {\gausslowerBrev} -- cycle;
\draw[densely dashed,thick] plot coordinates {\gaussupper};
\draw[thick] plot coordinates {\gausslowerB};
\draw[->] (-3.05,0)--(1.65,0) node[right] {$z$};
\draw[->] (-3,0)--(-3,.043);
\foreach \x in {-3,-2,-1,0,1}
 {\draw (\x,0)--(\x,-.0006)
 node[below,font=\scriptsize] {\x};}
\foreach \y/\lab in {.01/.01,.02/.02,.03/.03,.04/.04}
 {\draw (-3,\y)--(-3.06,\y)
 node[left,font=\scriptsize] {\lab};}
\node[font=\small] at (-.75,.045) {Action 2};
\end{scope}

\end{tikzpicture}}
\caption{Sharp conditional source bounds for contributions
from the original class-3 decision region ($\sigma=2$),
with densities relative to Lebesgue measure. Shading spans
the lower and upper bounds; the dashed curve is total matched
density $g_{\mathrm{Leb}}(z)$, which coincides with the upper
bound for actions 1 and 2. Action 3 has zero contribution
from this region.}
\label{fig:sourcegauss}
\end{figure}

For $\sigma=2$, Table~\ref{tab:sourcegauss} reports the integrated sharp bounds, and Figure~\ref{fig:sourcegauss} describes how these bounds vary across reports. The different intervals associated with actions 1 and 2 reveal features of the origins of information loss that cannot be determined from $g_{\mathrm{Leb}}$ alone.

The example also illustrates the distinction between matched residual contributions and the residual losses actually incurred under a specified reported-data Bayes rule, as established in Section~\ref{sec:allplans}. By \eqref{eq:actualregret}, the latter are accounted for by the matched action--report marginal associated with the action selected at each report.

In particular, at $z=0$ the reported-data Bayes rule selects class 2, and the source bounds show that its residual losses originate entirely from observations in $B_3$. At $z=1$, the reported-data Bayes rule selects class 3, so its residual losses originate outside $B_3$. Nevertheless, the matched contribution associated with action 2 still originates inside $B_3$. The simultaneous matching of residual losses thus provides a description of the contributions underlying information loss that goes beyond the losses incurred under the reported-data Bayes rule.

Finally, because the original optimal classes are unique almost everywhere, $\kappa=2$ almost everywhere under any positive feasible lifted plan, as discussed in Section~\ref{sec:conflicts}.

\begin{table}[htbp]
\centering
\caption{Sharp integrated bounds on the matched contribution
from the full-data class-3 decision region, $\sigma=2$.
Each action's total matched mass is $\Xi_K(\mathbb R)$.}
\label{tab:sourcegauss}
\begin{tabular}{ccc}
\hline
Action & Lower bound & Upper bound\\
\hline
1 & 0.00350 & 0.03473 \\
2 & 0.03188 & 0.03473 \\
3 & 0.00000 & 0.00000 \\
\hline
\end{tabular}
\end{table}

\subsubsection*{A decision-preserving additional statistic}

The original Bayes rule described above provides a simple example of how a statistic can recover the lost information without recovering the discarded observation. Define the binary statistic
\(
 T_*(z,w)=\one_{\{|w|>h(z)\}}.
\)
Given $Z=z$ and $T_*=1$, class 3 is optimal; given $Z=z$ and $T_*=0$, the better of classes 1 and 2 is optimal, up to null sets. Hence the augmented observation $(Z,T_*)$ preserves the minimum Bayes risk of $(Z,W)$ by Proposition~\ref{prop:preserve}. Theorem~\ref{thm:refinement} implies that every optimal residual matching plan for the reduction to $Z$ assigns all its mass to tuples whose original observations do not all have the same value of $T_*$. Thus the gain from this one-bit statistic is exactly $\Xi_K(\Y)$, even though it does not reconstruct $W$ or in general preserve the experiment for other losses. This is an oracle illustration: the statistic uses the specified class model and prior.

The same number of possible values for an additional statistic need not imply the same recovery of decision-relevant information. To illustrate this point, consider instead the statistic $T_t(z,w)=\one_{\{|w|>t\}}$, where the threshold $t$ does not depend on the retained coordinate $z$.

By Theorem~\ref{thm:refinement}, the value of retaining $T_t$ is the smallest amount of residual mass separated by $T_t$ across all optimal plans associated with the reduction of $(Z,W)$ to $Z$. Alternatively, by \eqref{eq:finitegain}, this value can be calculated as the difference between the common residual mass before and after partitioning the original observation space according to the two possible values of $T_t$.

Write $b_i(z)=\varphi(z-\mu_i)$ and $q_i(t)=2\Phi(t/\sigma_i)-1$. Conditional independence of $Z$ and $W$ within each class implies that the joint class-conditional densities associated with $(Z,T_t)$ are $b_i(z)q_i(t)$ for $T_t=0$, and $b_i(z)[1-q_i(t)]$ for $T_t=1$.

Using the upper-envelope representation of $\Xi_K$ derived above from Theorem~\ref{thm:main}, the reduction in minimum Bayes risk is therefore
\[
 \frac{1}{3}\int_{\mathbb R}
 \left\{
 \max_i b_i(z)q_i(t)
 +\max_i b_i(z)[1-q_i(t)]
 -\max_i b_i(z)
 \right\}\dd z.
\]

For $\sigma=2$, numerical integration gives reductions of $.02101$, $.02813$, and $.02680$ for $t=1,1.5,2$, respectively, compared with the total information loss of $.03473$.

By Theorem~\ref{thm:refinement}, these reductions equal the minimum amounts of matched residual mass that the corresponding statistics separate across optimal plans. Although each statistic has two possible values, they differ in the amount of decision-relevant information they recover. This comparison concerns specified population distributions and candidate statistics; it is not a claim about the optimal threshold or its estimation from training data.

\subsection{Ordered inventory decisions}\label{sec:newsvendor}

To illustrate the ordered convex result in a decision problem other than classification, consider a retailer who orders $a$ units before observing nonnegative integer-valued demand $D$. For unit overage and underage costs $c_o,c_u>0$, the loss is $L(D,a)=c_o(a-D)_++c_u(D-a)_+$. Let $X$ denote the original forecast, $m_a(x)=\EE[L(D,a)\mid X=x]$, and $F_{D\mid X}(j\mid x)$ be the conditional demand distribution function. When the order quantity increases from $j$ to $j+1$, the cost increases by $c_o$ if $D\leq j$ and decreases by $c_u$ otherwise. Hence
\begin{equation}\label{eq:newsdiff}
 d_j(x)=m_{j+1}(x)-m_j(x)
 =(c_o+c_u)\{F_{D\mid X}(j\mid x)-\tau\},
 \qquad \tau=\frac{c_u}{c_o+c_u}.
\end{equation}
Because $F_{D\mid X}(j\mid x)$ is nondecreasing in $j$, the slope condition in Theorem~\ref{thm:ordered} holds for consecutive integer order quantities. Consequently, the measure of information loss associated with a reporting mechanism $K$ can be decomposed as
\(
 \Xi_K=\sum_j\Xi_{K,j},
\)
where
\(
 \Xi_{K,j}=(R_j^+K)\wedge(R_j^-K),
 \; R_j^\pm=(\pm d_j)_+Q_X.
\)
The two measures $R_j^+$ and $R_j^-$ account for the opposing residual losses associated with the decision of whether to order more than $j$ units. By Theorems~\ref{thm:main} and \ref{thm:ordered}, the increase in minimum expected inventory cost is therefore
\(
 V_{\calE K}-V_{\calE}
 =\sum_j\Xi_{K,j}(\Y).
\)
The contribution of each threshold can thus be calculated separately through a binary residual matching problem.

Suppose $X$ takes three equally probable values $L,M,H$ (low, medium and high forecasts), demand takes values $0,1,2$, and the available order quantities are $0,1,2$. Take $c_o=1,c_u=2$ and the conditional demand probabilities in Table~\ref{tab:newsdata}.

\begin{table}[htbp]
\centering\small
\caption{Conditional demand probabilities and expected
inventory costs. Bold entries identify optimal inventory
quantities given the original forecast.}
\label{tab:newsdata}
\begin{tabular}{c|rrr|rrr}
\hline
&\multicolumn{3}{c|}{$\Pr(D=d\mid X=x)$}
&\multicolumn{3}{c}{$m_a(x)$}\\
$x$ & $d=0$ & $d=1$ & $d=2$ & $a=0$ & $a=1$ & $a=2$\\
\hline
$L$ & .90 & .05 & .05 & $\mathbf{.30}$ & 1.00 & 1.85\\
$M$ & .40 & .50 & .10 & 1.40 & $\mathbf{.60}$ & 1.30\\
$H$ & .10 & .30 & .60 & 3.00 & 1.30 & $\mathbf{.50}$\\
\hline
\end{tabular}
\end{table}

Under the original forecast, the optimal order quantities are $0,1,2$ for forecasts $L,M,H$, respectively. Hence, the minimum expected inventory cost associated with the original experiment is $7/15$.

Consider two reporting mechanisms. Mechanism $K_A$ pools forecasts $L$ and $M$ while revealing $H$, whereas mechanism $K_B$ pools forecasts $M$ and $H$ while revealing $L$. To determine how much decision-relevant information each mechanism destroys, and which marginal inventory decisions account for this loss, I apply the decomposition in Theorem~\ref{thm:ordered}.

For each threshold $j$, the total common mass of the transformed threshold-specific residual measures is $\Delta_j(K)=\Xi_{K,j}(\Y)$. Since the forecast and report spaces are finite in the present example, this quantity can be calculated as
\[
 \Delta_j(K)=\sum_y\min\left\{
 \sum_x[d_j(x)]_+Q_X(\{x\})K(y\mid x),
 \sum_x[-d_j(x)]_+Q_X(\{x\})K(y\mid x)
 \right\}.
\]

Consider first mechanism $K_A$. Table~\ref{tab:newsdata} gives $d_0(L)=.7$ and $d_0(M)=-.8$. Since the two forecasts are equally probable and give rise to the same report, the common residual mass associated with the lower threshold is
\(
 \Delta_0(K_A)=\min\{.7/3,.8/3\}=7/30.
\)
At the upper threshold, both pooled forecasts favour not ordering the additional unit. No common mass arises at the report revealing $H$, so $\Delta_1(K_A)=0$.

Under mechanism $K_B$, the opposing residual losses arise instead at the upper threshold, where $d_1(M)=.7$ and $d_1(H)=-.8$. Applying the same binary matching argument gives $\Delta_1(K_B)=7/30$, whereas $\Delta_0(K_B)=0$.

Consequently,
\begin{equation}\label{eq:newsprofiles}
 (\Delta_0(K_A),\Delta_1(K_A))=(7/30,0),
 \qquad
 (\Delta_0(K_B),\Delta_1(K_B))=(0,7/30).
\end{equation}
By Theorem~\ref{thm:ordered}, summing the threshold-specific common masses gives the increase in minimum expected inventory cost. Both mechanisms therefore yield minimum expected inventory cost
\(
 \frac{7}{15}+\frac{7}{30}=\frac{7}{10}.
\)
Although the increases in minimum expected cost coincide, their decompositions across inventory thresholds differ.

The distinction between the two decompositions in \eqref{eq:newsprofiles} is consequential for the informational value of retaining additional statistics of the original forecast.

Consider the statistics
\(
 T_L(X)=\one_{\{X=L\}},
 \;
 T_H(X)=\one_{\{X=H\}}.
\)
Under mechanism $K_A$, retaining $T_L$ distinguishes the two pooled forecasts. Consequently, an original optimal inventory quantity can be recovered from $(Y,T_L)$, and Proposition~\ref{prop:preserve} implies that the augmented reporting mechanism preserves minimum expected inventory cost.

By Theorem~\ref{thm:refinement}, retaining $T_L$ therefore separates all the matched residual mass in every optimal matching plan associated with $K_A$. In contrast, $T_H$ is already a function of the report under $K_A$ and hence recovers no additional decision-relevant information. Applying the same argument to $K_B$ reverses the roles of the two statistics.

Thus, although the scalar measures of information loss coincide, the decompositions provided by Theorem~\ref{thm:ordered} identify different distinctions between original forecasts that are relevant to recovering the lost information. Theorem~\ref{thm:refinement} characterizes the informational value of retaining statistics that make these distinctions.

This distinction can persist when the additional signals are imperfect, as illustrated in Appendix~\ref{supp-app:newsacquisition}.
\section{Discussion}\label{sec:discussion}

The increase in minimum Bayes risk under processing is an
established measure of information loss for a specified
prior and loss. I have investigated its origins through the
common mass that processing creates between residual loss
measures. Although the amount of newly matched residual mass
at each report is uniquely determined, the contributions
from the original observations need not be. The sharp
source-profile bounds characterize which features of these
contributions are invariant across optimal matching plans.

The characterization of the value of an additional statistic
establishes the statistical significance of this
nonuniqueness. Distinguishing between the original
observations involved in a particular residual match need
not preclude alternative matches. The reduction in minimum
Bayes risk is therefore characterized by the least mass
separated across optimal matching plans. As the illustrations
demonstrate, two reporting mechanisms associated with the
same magnitude of information loss can differ in terms of
which additional statistics are valuable to retain. This
perspective complements the classical comparison of
statistical experiments by relating the origins of
information loss to its recovery in a specified decision
problem.

Several statistical questions remain. How can the origins
of information loss and the value of candidate statistics
be estimated from samples with statistical guarantees?
Can the representation guide the construction of
low-dimensional statistics that preserve decision-relevant
information across a collection of decision problems?
The present results provide a measure-theoretic foundation
for investigating these questions.

\clearpage
\appendix
\renewcommand{\thesection}{S.\arabic{section}}
\renewcommand{\theHsection}{supp.\arabic{section}}
\setcounter{figure}{0}
\setcounter{table}{0}
\renewcommand{\thefigure}{S.\arabic{figure}}
\renewcommand{\thetable}{S.\arabic{table}}
\renewcommand{\theHfigure}{supp.\arabic{figure}}
\renewcommand{\theHtable}{supp.\arabic{table}}

\section*{Appendices}
The appendices contain detailed proofs, additional illustrations,
and further connections with statistical information and the
comparison of experiments.

\section{Proof of Theorem~\ref{thm:partition}}\label{supp-sup:thm:partition}
\begin{proof}
I first establish the necessity of the restrictions in \eqref{eq:polytope}. Let $\Lambda^*\in\mathcal O_K$ and let $w_d=d\Lambda^*(B_d,\cdot)/dQ_Y$ for each $d\in\mathcal D$. Because the sets $(B_d)_{d\in\mathcal D}$ form a partition of $\X^k$, for every measurable set $C\subseteq\Y$ we have
\(
 \sum_{d\in\mathcal D}\Lambda^*(B_d\times C)
 =\Lambda^*(\X^k\times C)
 =\Lambda_Y^*(C)
 =\Xi_K(C),
\)
where the last equality follows from the optimality of $\Lambda^*$. Taking densities with respect to $Q_Y$ yields
\(
 \sum_{d\in\mathcal D}w_d(y)=g(y)
\)
for $Q_Y$-almost every $y$.

Next, fix an action $a\in\Ac$ and a region $B_a^j$, where $j\in I_a$. The union of the sets $B_d$ over all profiles satisfying $d_a=j$ consists precisely of those tuples of original observations for which $x_a\in B_a^j$. Consequently, for every measurable set $C\subseteq\Y$,
\begin{align*}
 \sum_{d:d_a=j}\Lambda^*(B_d\times C)
=\Lambda^*_{aY}(B_a^j\times C)\leq S_a(B_a^j\times C),
\end{align*}
where the inequality follows from the feasibility of $\Lambda^*$. Taking densities with respect to $Q_Y$ gives
\(
 \sum_{d:d_a=j}w_d(y)\leq s_{aj}(y)
\)
for $Q_Y$-almost every $y$. Because there are finitely many actions and regions, these inequalities and the preceding equality hold simultaneously outside a common $Q_Y$-null set. Hence, $w$ is a measurable selection of $\mathcal W$ up to a $Q_Y$-null set.

I next establish sufficiency. Let $w:\Y\to\mathbb R_+^{\mathcal D}$ be a measurable function satisfying $w(y)\in\mathcal W(y)$ for $Q_Y$-almost every $y$. The objective is to construct an optimal partial transport plan whose profile densities coincide with the prescribed functions $w_d$.

To this end, consider the restriction of $S_a$ to $B_a^j\times\Y$. Its $\Y$-marginal is the measure $s_{aj}Q_Y$. Because $\X$ and $\Y$ are standard Borel spaces, this restricted measure admits a disintegration with respect to its $\Y$-marginal. That is, there exists a probability kernel $H_{aj}$ from $\Y$ to $\X$ such that
\[
 \one_{B_a^j}(x)S_a(dx,dy)
 =H_{aj}(dx\mid y)s_{aj}(y)Q_Y(dy).
\]
If the restricted measure is zero, an arbitrary probability kernel may be used.

Because the measure on the left is concentrated on $B_a^j\times\Y$, the kernel satisfies
\(
 H_{aj}(B_a^j\mid y)=1
\)
for $s_{aj}Q_Y$-almost every $y$. Thus, at reports for which residual mass is available from region $B_a^j$ for action $a$, the kernel describes how that mass is distributed over the original observations in the region.

For each source profile $d\in\mathcal D$, the prescribed density $w_d$ determines how much residual mass is to be matched according to that profile. The kernels $H_{a,d_a}$ provide a way to allocate this mass over the original observations within the corresponding regions. Using these kernels, define
\begin{equation}\label{supp-eq:partitionlift}
 \Lambda^w(dx_1,\ldots,dx_k,dy)
 =\sum_{d\in\mathcal D}
 w_d(y)Q_Y(dy)
 \prod_{a\in\Ac}H_{a,d_a}(dx_a\mid y).
\end{equation}
Because the kernels are probability kernels and $\sum_dw_d=g$ almost everywhere, where $\int_\Y g\,dQ_Y=\Xi_K(\Y)<\infty$, $\Lambda^w$ is a finite nonnegative measure on $\X^k\times\Y$.

I first verify that $\Lambda^w$ reproduces the prescribed profile densities. By the restrictions in \eqref{eq:polytope},
\[
 0\leq w_d(y)
 \leq\sum_{e:e_a=d_a}w_e(y)
 \leq s_{a,d_a}(y)
\]
for every $a\in\Ac$ and $d\in\mathcal D$, outside a common $Q_Y$-null set. Thus, the measure $w_dQ_Y$ is dominated by each of the measures $s_{a,d_a}Q_Y$. It follows that
\(
 H_{a,d_a}(B_a^{d_a}\mid y)=1
\)
for $w_dQ_Y$-almost every $y$ and every $a\in\Ac$. Consequently, the summand in \eqref{supp-eq:partitionlift} associated with profile $d$ is concentrated on $B_d\times\Y$.

Because the sets $B_d$ are pairwise disjoint, only the summand associated with profile $d$ contributes to the restriction of $\Lambda^w$ to $B_d\times\Y$. Hence, for every measurable set $C\subseteq\Y$,
\begin{align*}
 \Lambda^w(B_d\times C)=\int_C w_d(y)
 \prod_{a\in\Ac}
 H_{a,d_a}(B_a^{d_a}\mid y)\,Q_Y(dy)=\int_C w_d(y)\,Q_Y(dy).
\end{align*}
This establishes that $\Lambda^w(B_d,dy)=w_d(y)Q_Y(dy)$ for every $d\in\mathcal D$.

It remains to verify that $\Lambda^w$ is an optimal partial transport plan. For each action $a\in\Ac$, integrating out the original observations associated with the other actions in \eqref{supp-eq:partitionlift} yields
\begin{align*}
 \Lambda^w_{aY}(dx,dy)
 &=\sum_{d\in\mathcal D}
 w_d(y)H_{a,d_a}(dx\mid y)Q_Y(dy)\\
 &=\sum_{j\in I_a}
 \left(\sum_{d:d_a=j}w_d(y)\right)
 H_{aj}(dx\mid y)Q_Y(dy)\\
 &\leq\sum_{j\in I_a}
 s_{aj}(y)H_{aj}(dx\mid y)Q_Y(dy)\\
 &=\sum_{j\in I_a}\one_{B_a^j}(x)S_a(dx,dy)\\
 &=S_a(dx,dy),
\end{align*}
where the inequality follows from \eqref{eq:polytope} and the last equality follows because $(B_a^j)_{j\in I_a}$ is a partition of $\X$. Hence, $\Lambda^w$ is feasible for the maximal partial matching problem \eqref{eq:lift}.

Moreover, integrating out all the original observations in \eqref{supp-eq:partitionlift} and using the equality in \eqref{eq:polytope} gives
\[
 \Lambda_Y^w(dy)
 =\left(\sum_{d\in\mathcal D}w_d(y)\right)Q_Y(dy)
 =g(y)Q_Y(dy)
 =\Xi_K(dy).
\]
Consequently, the total mass of $\Lambda^w$ equals $\Xi_K(\Y)$, which, by \eqref{eq:mainvalue}, is the optimal value of \eqref{eq:lift}. Thus, $\Lambda^w\in\mathcal O_K$, completing the proof.
\end{proof}

\section{Proof of Corollary~\ref{cor:profiles}}\label{supp-sup:cor:profiles}
\begin{proof}
I first establish the bounds in \eqref{eq:profilebounds}. Let $\Lambda^*\in\mathcal O_K$ and let $w$ denote its collection of profile densities. Because $D=d$ on $B_d$ and the sets $B_d$ partition $\X^k$, we have
\begin{align*}
 \int_{\X^k\times C}c(D)\,d\Lambda^*
 =\sum_{d\in\mathcal D}
 c(d)\Lambda^*(B_d\times C)=\int_C\sum_{d\in\mathcal D}
 c(d)w_d(y)\,Q_Y(dy).
\end{align*}
By Theorem~\ref{thm:partition}, $w(y)\in\mathcal W(y)$ for $Q_Y$-almost every $y$. Consequently,
\[
 \min_{v\in\mathcal W(y)}
 \sum_{d\in\mathcal D}c(d)v_d
 \leq
 \sum_{d\in\mathcal D}c(d)w_d(y)
 \leq
 \max_{v\in\mathcal W(y)}
 \sum_{d\in\mathcal D}c(d)v_d
\]
for $Q_Y$-almost every $y$. Integrating these inequalities over $C$ yields the bounds in \eqref{eq:profilebounds}.

To establish that the bounds are sharp, it is necessary to show that the pointwise minima and maxima can be attained by measurable selections of $\mathcal W$. I first establish their pointwise attainment and then address the measurability of the selections.

Because $\mathcal O_K$ is nonempty, the necessity part of Theorem~\ref{thm:partition} implies that $\mathcal W(y)$ is nonempty for $Q_Y$-almost every $y$. Moreover, $\mathcal W(y)$ is closed because it is defined by finitely many linear equality and inequality restrictions. It is bounded because its components are nonnegative and sum to the finite quantity $g(y)$. Hence, $\mathcal W(y)$ is compact for $Q_Y$-almost every $y$. Because the score is a linear function of $w$, its minimum and maximum over $\mathcal W(y)$ are attained at vertices of the polytope.

To establish the existence of measurable selections attaining these extrema, observe that the coefficients of the linear restrictions defining $\mathcal W(y)$ do not depend on $y$. Only the right-hand sides, given by $g(y)$, the functions $s_{aj}(y)$, and zero for the nonnegativity restrictions, can enter the determination of the vertices. These functions are measurable.

Let $N=|\mathcal D|$. At every vertex of $\mathcal W(y)$, there exist $N$ linearly independent active constraints, where an inequality constraint is said to be active if it holds with equality at the vertex. These constraints can include the equality constraint, the capacity constraints, and the nonnegativity constraints. Because the constraint matrix is fixed and contains finitely many rows, there are finitely many possible selections of $N$ linearly independent constraints. For each such selection, the corresponding system of linear equations has a unique solution, which is a measurable linear function of the right-hand sides of the selected constraints. This yields a finite collection of measurable candidate solutions containing all vertices of $\mathcal W(y)$.

Whether a candidate solution belongs to $\mathcal W(y)$ can be determined by checking the restrictions in \eqref{eq:polytope}. Because these restrictions involve only measurable functions, the set of reports at which a candidate is feasible is measurable. Similarly, the score associated with each candidate is a measurable function of $y$. Enumerating the candidates in a fixed order and choosing the first feasible candidate attaining the smallest score therefore defines a measurable selection $w^-$ of $\mathcal W$. The analogous construction using the largest score defines a measurable selection $w^+$. On the exceptional $Q_Y$-null set, define both functions to be zero.

Thus, for $Q_Y$-almost every $y$,
\begin{align*}
 \sum_{d\in\mathcal D}c(d)w_d^-(y)
 =\min_{w\in\mathcal W(y)}
 \sum_{d\in\mathcal D}c(d)w_d,\quad
 \sum_{d\in\mathcal D}c(d)w_d^+(y)
 =\max_{w\in\mathcal W(y)}
 \sum_{d\in\mathcal D}c(d)w_d.
\end{align*}
Both expressions are integrable because their absolute values are bounded by $\max_{d\in\mathcal D}|c(d)|g(y)$ and $\int_\Y g\,dQ_Y=\Xi_K(\Y)<\infty$.

By Theorem~\ref{thm:partition}, there exist optimal partial transport plans $\Lambda^-$ and $\Lambda^+$ whose profile densities are $w^-$ and $w^+$, respectively. Substituting these plans into the integral in the statement of the corollary establishes that the lower and upper bounds in \eqref{eq:profilebounds} are attained.

Finally, for any $\alpha\in[0,1]$, consider the measure
\(
 \Lambda^\alpha=(1-\alpha)\Lambda^-+\alpha\Lambda^+.
\)
Because the feasibility restrictions are linear in the transport plan, $\Lambda^\alpha$ is feasible. Moreover, because both $\Lambda^-$ and $\Lambda^+$ have total mass $\Xi_K(\Y)$, so does $\Lambda^\alpha$. Hence, $\Lambda^\alpha$ is optimal. By linearity of integration,
\begin{align*}
 \int_{\X^k\times C}c(D)\,d\Lambda^\alpha
 =(1-\alpha)\int_{\X^k\times C}c(D)\,d\Lambda^-+\alpha\int_{\X^k\times C}c(D)\,d\Lambda^+.
\end{align*}
Varying $\alpha$ over $[0,1]$ therefore yields every value between the lower and upper bounds, completing the proof.
\end{proof}

\section{Proof of Corollary~\ref{cor:source}}\label{supp-sup:cor:source}
\begin{proof}
By Theorem~\ref{thm:partition}, it suffices to establish the bounds and their attainability over the conditional polytope $\mathcal W(y)$. I first consider the problem at a fixed report $y$ for which the restrictions in \eqref{eq:polytope} hold and the relevant densities are finite. To simplify notation, I suppress the dependence of $g$, $s_a^1$, and $s_a^0$ on $y$.

For any $w\in\mathcal W(y)$, let
\(
 v_a=\sum_{d:d_a=1}w_d
\)
denote the density of matched residual mass associated with action $a$ originating from region $B_a$. Because the total density of matched residual mass is $g$, the corresponding density originating from outside $B_a$ is $g-v_a$. The capacity restrictions in \eqref{eq:polytope} therefore imply that
\(
 0\leq v_a\leq s_a^1
 \;\text{and}\;
 0\leq g-v_a\leq s_a^0.
\)
Rearranging these inequalities gives
\(
 \max\{0,g-s_a^0\}
 \leq v_a
 \leq\min\{g,s_a^1\},
\)
which establishes the bounds in \eqref{eq:marginalbounds}.

I next establish that these bounds are attainable. More generally, I show that any collection of marginal source contributions satisfying $\ell_a\leq v_a\leq u_a$ for every $a\in\Ac$ can be realized by a feasible collection of source profile densities.

If $g=0$, the only feasible collection of profile densities is the zero vector, and the conclusion follows immediately. Suppose therefore that $g>0$. For each action $a$, define a probability distribution on $\{0,1\}$ by
\(
 p_a(1)=\frac{v_a}{g},
 \;
 p_a(0)=1-\frac{v_a}{g}.
\)
Using these probability distributions, define the profile densities
\[
 w_d=g\prod_{a\in\Ac}p_a(d_a),
 \qquad d\in\mathcal D.
\]
Because each $p_a$ is a probability distribution,
\(
 \sum_{d\in\mathcal D}w_d=g.
\)
Moreover, summing over all profiles for which $d_a=1$ gives
\(
 \sum_{d:d_a=1}w_d=gp_a(1)=v_a,
\)
whereas summing over all profiles for which $d_a=0$ gives $g-v_a$. By the assumed restrictions on $v_a$, these quantities do not exceed $s_a^1$ and $s_a^0$, respectively. Hence, $w\in\mathcal W(y)$. In particular, choosing $v_a$ equal to either $\ell_a$ or $u_a$ establishes the pointwise attainability of the marginal bounds.

I now turn to the joint source contribution $w_{(1,\ldots,1)}$. Because every profile contributing to this quantity has $d_a=1$ for every action $a$, we have
\(
 w_{(1,\ldots,1)}
 \leq\sum_{d:d_a=1}w_d
 \leq s_a^1
\)
for every $a\in\Ac$. Moreover, $w_{(1,\ldots,1)}\leq g$, because the total density of matched residual mass is $g$. Combining these inequalities gives the upper bound in \eqref{eq:jointbounds}.

To establish the lower bound, observe that every profile other than $(1,\ldots,1)$ has at least one action $a$ for which $d_a=0$. Consequently,
\begin{align*}
 g-w_{(1,\ldots,1)}=\sum_{d\neq(1,\ldots,1)}w_d\leq\sum_{a\in\Ac}\sum_{d:d_a=0}w_d\leq\sum_{a\in\Ac}s_a^0.
\end{align*}
Rearranging this inequality and using the nonnegativity of $w_{(1,\ldots,1)}$ yields the lower bound in \eqref{eq:jointbounds}.

It remains to establish the pointwise attainability of the joint bounds. Suppose again that $g>0$. To construct feasible profile densities, consider the interval $[0,g)$ equipped with Lebesgue measure, denoted by $\lambda$. For each action $a$, choose a measurable subset $E_a$ of this interval. Membership in $E_a$ represents a contribution originating from region $B_a$, whereas membership in its complement represents a contribution originating from outside $B_a$.

Given such sets, define
\[
 w_d=\lambda\left(
 \bigcap_{a\in\Ac}E_a^{d_a}
 \right),
 \qquad d\in\mathcal D,
\]
where $E_a^1=E_a$ and $E_a^0=[0,g)\setminus E_a$. The sets appearing in this expression partition $[0,g)$. Hence, $\sum_dw_d=g$. Moreover,
\(
 \sum_{d:d_a=1}w_d=\lambda(E_a),
 \;
 \sum_{d:d_a=0}w_d=g-\lambda(E_a).
\)
Thus, the resulting profile densities belong to $\mathcal W(y)$ whenever $\ell_a\leq\lambda(E_a)\leq u_a$ for every $a\in\Ac$. The joint source contribution is
\(
 w_{(1,\ldots,1)}
 =\lambda\left(\bigcap_{a\in\Ac}E_a\right).
\)

To attain the upper bound, let $E_a=[0,u_a)$ for every action $a$. Because $\lambda(E_a)=u_a$, the resulting profile densities are feasible. Furthermore, these sets are nested, so their intersection has Lebesgue measure $\min_a u_a$. Consequently,
\[
 w_{(1,\ldots,1)}
 =\min_{a\in\Ac}u_a
 =\min\{g,s_1^1,\ldots,s_k^1\}
 =u_{\cap}.
\]

To attain the lower bound, choose the sets $E_a$ to have Lebesgue measures $\ell_a$. Their complements must therefore have measures
\(
 q_a=g-\ell_a=\min\{g,s_a^0\}.
\)
The objective is to make the intersection of the sets $E_a$ as small as possible, or, equivalently, to make the union of their complements as large as possible.

To this end, arrange intervals of lengths $q_1,\ldots,q_k$ consecutively around a circle of circumference $g$, identified with the interval $[0,g)$. Let these intervals represent the complements of $E_1,\ldots,E_k$. Because $0\leq q_a\leq g$, each complement has the required Lebesgue measure. If $\sum_a q_a\leq g$, the complements do not overlap except possibly at their endpoints. If $\sum_a q_a>g$, their union covers the entire circle. Thus,
\(
 \lambda\left(\bigcup_{a\in\Ac}E_a^c\right)
 =\min\left\{g,\sum_{a\in\Ac}q_a\right\}.
\)
It follows that
\begin{align*}
 w_{(1,\ldots,1)}=g-\lambda\left(\bigcup_{a\in\Ac}E_a^c\right)=\left[g-\sum_{a\in\Ac}q_a\right]_+=\left[g-\sum_{a\in\Ac}s_a^0\right]_+=\ell_{\cap},
\end{align*}
where the penultimate equality follows from $q_a=\min\{g,s_a^0\}$. Indeed, if any $s_a^0\geq g$, both positive parts are zero; otherwise, $q_a=s_a^0$ for every action $a$.

Because $\lambda(E_a)=\ell_a$, the resulting profile densities are feasible. This establishes the pointwise attainability of the lower joint bound. When $g=0$, both joint bounds are attained by the zero vector.

The marginal and joint source contributions considered above are linear functions of the profile densities. By the measurable selection argument in the proof of Corollary~\ref{cor:profiles}, there exist measurable selections of $\mathcal W$ attaining each of their pointwise lower and upper bounds for $Q_Y$-almost every report. Theorem~\ref{thm:partition} then ensures that each such selection is realized by an optimal partial transport plan on the original spaces. Consequently, integrating the corresponding bounds over any measurable set of reported observations yields sharp bounds on the amount of residual mass associated with the specified contribution.
\end{proof}

\section{Proof of Theorem~\ref{thm:ordered}}\label{supp-app:ordered}
For $j=0,\ldots,n-1$ write $\ell_j=a_{j+1}-a_j>0$. The slope condition implies that the negative differences $d_j(x)$ occur before the positive differences, apart from possible zeros. Hence
\begin{align*}
 \min_i m_i(x)&=m_0(x)+\sum_j\min\{d_j(x),0\},\\
 r_i(x)&=\sum_{j<i}(d_j(x))_++\sum_{j\geq i}(-d_j(x))_+.
\end{align*}
In particular, the original residual measures decompose as
\begin{equation}\label{supp-eq:orderedresidual}
 R_{a_i}=\sum_{j<i}R_j^++\sum_{j\geq i}R_j^-.
\end{equation}
Let $p_j(y)=\EE_J[(d_j(X))_+\mid Y=y]$ and $q_j(y)=\EE_J[(-d_j(X))_+\mid Y=y]$. Conditional averaging preserves the ordering of $(p_j-q_j)/\ell_j$. Thus a cut index $i^*(y)$ can be chosen measurably (e.g., the number of strictly negative conditional slopes), so that $p_j\leq q_j$ for $j<i^*$ and $q_j\leq p_j$ for $j\geq i^*$. Taking the minimum of the corresponding conditional expected regrets gives
\[
 \frac{d\Xi_K}{dQ_Y}(y)=\min_i\left\{\sum_{j<i}p_j(y)+\sum_{j\geq i}q_j(y)\right\}=\sum_j\min\{p_j(y),q_j(y)\}.
\]
The last expression is the density of the sum in \eqref{eq:thresholddecomp}. A sign change condition on each original loss vector alone would not suffice without a corresponding property of the conditional averages; the slope assumption ensures both.

To construct an optimal plan, put $S_j^\pm(dx,dy)=R_j^\pm(dx)K(dy\mid x)$. For each threshold, choose a binary partial-matching measure $\Gamma_j(dx^+,dx^-,dy)$ with its two action--report marginals dominated by $S_j^+$ and $S_j^-$ and with report marginal $\Xi_{K,j}$. Existence follows by the same common-submeasure selection and construction with conditional kernels used in Theorem~\ref{thm:main} (it does not require the two measures to arise from a separate statistical experiment). Map this measure to the original lifted space by setting $x_i=x^-$ for $i\leq j$ and $x_i=x^+$ for $i>j$, leaving $y$ unchanged. Denote the resulting pushforward by $\Lambda_j$. Then $(\Lambda_j)_Y=\Xi_{K,j}$ and its $iY$ marginal is dominated by $S_j^-$ if $i\leq j$, and by $S_j^+$ otherwise. The measure $\Lambda^*=\sum_j\Lambda_j$ consequently has marginal $(\Lambda^*)_{iY}\leq R_{a_i}(dx)K(dy\mid x)$ by \eqref{supp-eq:orderedresidual}, and report marginal $\Xi_K$ by \eqref{eq:thresholddecomp}. It is optimal and concentrated on tuples with at most two distinct original observations. The standard Borel assumption ensures that this support condition is measurable.

Finally, the minimizing indices of each discrete convex loss vector form a nonempty interval of indices. For a feasible lifted plan the action--report marginal domination implies $r_i(x_i)>0$ almost everywhere under that plan for every $i$. Thus $a_i\notin A^*(x_i)$ and $\bigcap_i A^*(x_i)=\varnothing$. The exceptional set where the slope assumption fails carries no marginal mass because the residual measures are absolutely continuous with respect to $Q_X$. For a finite collection of nonempty intervals of indices, an empty intersection implies that the largest lower endpoint exceeds the smallest upper endpoint, so the corresponding two intervals are disjoint. Therefore $\kappa=2$ almost everywhere under every feasible plan with positive mass. This proves the theorem.

\section{Successive processing and risk-set geometry}\label{supp-sec:example}
The following finite example provides another
illustration of the distinction between pairwise
nonempty intersections and a nonempty joint
intersection of optimal-action sets discussed in
Section~\ref{sec:conflicts}.

\subsection{Successive processing with three actions}
Consider three equally likely states, $\Theta=\{1,2,3\}$. The original experiment $\calE$ reveals the state: observation $x_i$ occurs with probability one under state $i$. There are three actions, with loss matrix
\[
\begin{array}{c|ccc}
& a=1&a=2&a=3\\\hline
x_1&0&0&1\\
x_2&1&0&0\\
x_3&0&1&0
\end{array}.
\]
At $x_1$, actions 1 and 2 are optimal; at $x_2$, actions 2 and 3 are optimal; and at $x_3$, actions 1 and 3 are optimal. The optimal-action sets intersect pairwise, but no action is optimal at all three observations.

Consider two successive, deterministic processing steps. First, $K_1$ combines $x_1$ and $x_2$ into the report $y_{12}$ while retaining $x_3$ as $y_3$. The resulting experiment $\calF_1=\calE K_1$ still permits zero Bayes risk: choose action 2 at $y_{12}$ and action 1 or 3 at $y_3$. Next, $K_2$ combines $y_{12}$ and $y_3$ into a single report $y$, producing $\calF_2=\calE K_1K_2$. Now every action has expected loss $1/3$. Therefore
\[
V_{\calE}=V_{\calF_1}=0,\;\text{and}\; V_{\calF_2}=\tfrac13.
\]
The first transformation reduces the set of available decisions without increasing the minimum Bayes risk; the second makes an additional loss unavoidable.

\begin{figure}[t]
\centering
\begin{minipage}[t]{0.46\textwidth}
\centering
\textbf{(a) Attainable risk sets}\\[3pt]
\resizebox{\linewidth}{!}{%
\begin{tikzpicture}[x=2.15cm,y=2.05cm,>=stealth,baseline]
  \fill[gray!14] (0,0) rectangle (2,1);
  \fill[gray!39] (0,0) rectangle (1,1);
  \draw[thin] (0,0) rectangle (2,1);
  \draw[thin,densely dashed] (1,0) -- (1,1);
  \draw[line width=1.25pt] (0,1) -- (1,0);
  \fill (0,0) circle (1.35pt);
  \draw[->] (0,0) -- (2.23,0) node[right,font=\scriptsize] {$u=r_1+r_2$};
  \draw[->] (0,0) -- (0,1.19) node[above,font=\scriptsize] {$v=r_3$};
  \foreach \x in {1,2} \draw (\x,.02)--(\x,-.02) node[below,font=\scriptsize] {$\x$};
  \draw (.02,1)--(-.02,1) node[left,font=\scriptsize] {$1$};
  \node[font=\scriptsize,align=center] at (1.52,.55) {$\calE$};
  \node[font=\scriptsize,align=center] at (.72,.83) {$\calF_1$};
  \node[font=\scriptsize,fill=white,inner sep=1.2pt,rotate=-37] at (.56,.50) {$\calF_2$};
  \node[font=\scriptsize,anchor=north west] at (.045,.03) {$c=0$};
  \node[font=\scriptsize,align=left,anchor=west] at (1.05,.92) {$u+v=3c$};
  \draw[->,thin] (1.3,.87) -- (.86,.15);
\end{tikzpicture}}
\end{minipage}\hfill
\begin{minipage}[t]{0.50\textwidth}
\centering
\textbf{(b) Successive processing}\\[3pt]
\resizebox{\linewidth}{!}{%
\begin{tikzpicture}[x=1cm,y=1cm,>=stealth,baseline]
 \node[draw,rounded corners,inner sep=2pt,align=center,font=\small] (x1) at (0,1.1) {$x_1$\\$\{1,2\}$};
 \node[draw,rounded corners,inner sep=2pt,align=center,font=\small] (x2) at (0,0) {$x_2$\\$\{2,3\}$};
 \node[draw,rounded corners,inner sep=2pt,align=center,font=\small] (x3) at (0,-1.1) {$x_3$\\$\{1,3\}$};
 \node[draw,rounded corners,inner sep=3pt] (y12) at (2.1,.55) {$y_{12}$};
 \node[draw,rounded corners,inner sep=3pt] (y3) at (2.1,-1.1) {$y_3$};
 \node[draw,rounded corners,inner sep=3pt] (y) at (4.15,0) {$y$};
 \draw[->] (x1.east) -- (y12.west);
 \draw[->] (x2.east) -- (y12.west);
 \draw[->] (x3.east) -- (y3.west);
 \draw[->] (y12.east) -- (y.west);
 \draw[->] (y3.east) -- (y.west);
 \node[font=\scriptsize] at (1.05,1.25) {$K_1$};
 \node[font=\scriptsize] at (3.14,1.25) {$K_2$};
 \node[font=\scriptsize,align=center] at (2.1,-1.75) {$\Xi_{K_1}=0$};
 \node[font=\scriptsize,align=center] at (4.15,-1.18) {$\Xi_{K_1K_2}$\\$=\frac13\delta_y$};
\end{tikzpicture}}
\end{minipage}
\caption{Two views of the same information loss. (a) Exact projections of the nested attainable risk sets under the map $(r_1,r_2,r_3)\mapsto(u,v)=(r_1+r_2,r_3)$ for the stated loss matrix. The uniform-prior Bayes-risk levels are the lines $u+v=3c$: the first two sets admit $c=0$, while the third admits only $c=1/3$. (b) Pooling $x_1$ with $x_2$ preserves an optimal action and creates no simultaneous residual match; combining the two remaining reports creates matched residual mass $1/3$. Braces display the optimal actions at each original observation.}
\label{supp-fig:three}
\end{figure}
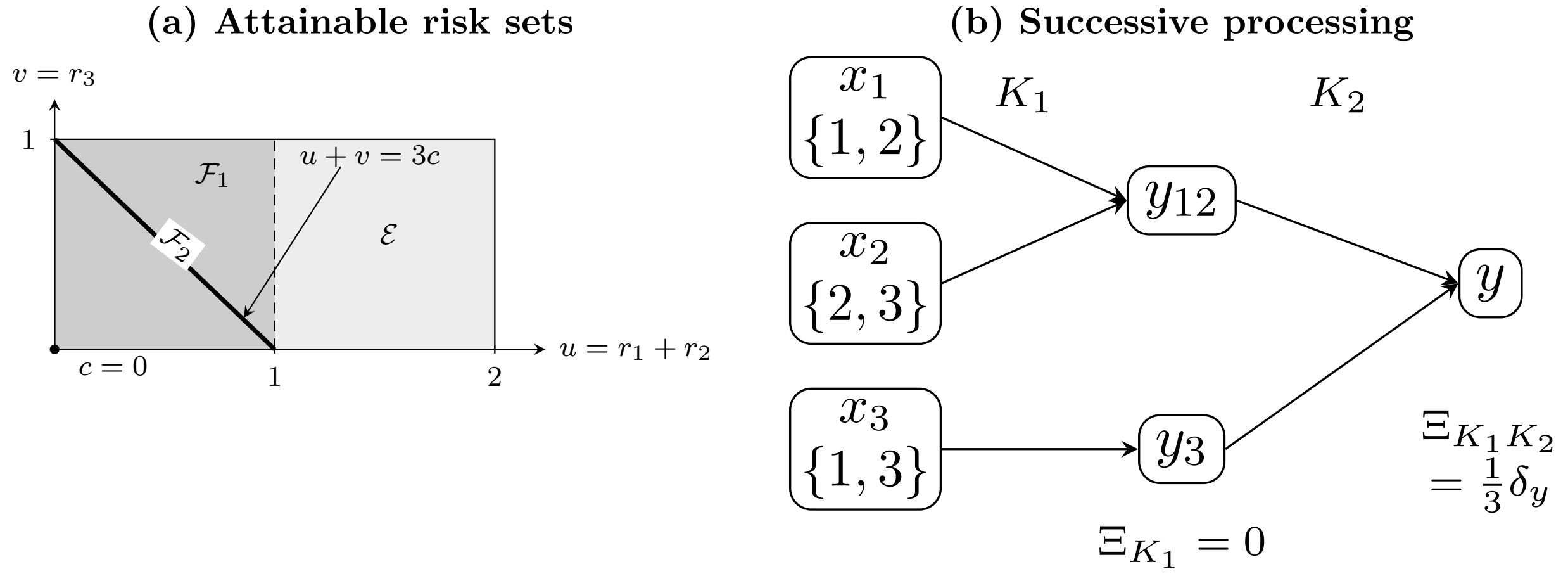

Risk-set geometry (e.g.,\citealp[Section~2.5]{youngsmith2005}) provides one way to see this distinction. For an experiment $\mathcal G$, let $\mathcal S_{\mathcal G}(L)\subseteq[0,1]^3$ be the set of vectors $(r_1,r_2,r_3)$ of frequentist risks attainable by randomized rules under the displayed loss matrix. Direct calculation gives
\begin{equation}\label{supp-eq:examplesets}
\begin{aligned}
\mathcal S_{\calE}(L)&=[0,1]^3,\\
\mathcal S_{\calF_1}(L)&=\{r\in[0,1]^3:r_1+r_2\leq1\},\\
\mathcal S_{\calF_2}(L)&=\{r\in[0,1]^3:r_1+r_2+r_3=1\}.
\end{aligned}
\end{equation}
With perfect observation, actions can be randomized separately at each state. Under $\calF_1$, if $\psi_a(y_{12})$ is the probability of action $a$ at the pooled report, then $r_1=\psi_3(y_{12})$ and $r_2=\psi_1(y_{12})$, while $r_3$ can be varied independently. Under $\calF_2$, the risk vector is $(\psi_3(y),\psi_1(y),\psi_2(y))$, whose coordinates sum to one. These convex sets are nested. For the uniform prior, Bayes risk is $(r_1+r_2+r_3)/3$. Thus its level sets are parallel planes in three dimensions. To depict them in two dimensions, set $u=r_1+r_2$ and $v=r_3$. The exact images of the three risk sets are the rectangles $[0,2]\times[0,1]$ and $[0,1]^2$, and the line segment $\{(u,v)\in[0,1]^2:u+v=1\}$, respectively. In Figure~\ref{supp-fig:three}(a), the level lines $u+v=3c$ touch the first two sets at the origin, but touch the third at $c=1/3$.

The partial-matching calculation explains the same change in terms of the loss-weighted measures. The original common component vanishes, and
\[
R_1=\tfrac13\delta_{x_2},\qquad
R_2=\tfrac13\delta_{x_3},\qquad
R_3=\tfrac13\delta_{x_1}.
\]
After $K_1$, the three residual measures are, respectively, $\tfrac13\delta_{y_{12}}$, $\tfrac13\delta_{y_3}$, and $\tfrac13\delta_{y_{12}}$. They still have no simultaneous common mass, so $\Xi_{K_1}=0$. After both steps, all three become $\tfrac13\delta_y$, giving
\[
\Xi_{K_1K_2}=\tfrac13\delta_y,
\qquad \Xi_{K_1K_2}(\{y\})=V_{\calF_2}-V_{\calE}.
\]
One optimal joint matching measure places mass $1/3$ at $(x_2,x_3,x_1,y)$: distinct original observations supply the three residual contributions to the same report. Figure~\ref{supp-fig:three}(b) shows the successive pooling. In particular, this example illustrates the measure decomposition in \eqref{eq:chain}: the first stage creates no new matching, whereas the second creates all of it.

\section{Further connections to statistical information and comparison of experiments}
\label{supp-sec:likelihood}

The matching geometry describes the structure of the optimal plans. Its total mass, however, is an established measure of information loss. I next relate the report marginal of the plans to other representations of that quantity. These connections separate the classical statistical identities from the additional source-allocation questions studied above.

\subsection{Statistical information and posterior regret}
Let $V_0=\min_a\int L(\theta,a)\Pi(d\theta)$ denote the risk without observing the experiment. The information measure of \citet{degroot1962} for the given loss is $\mathcal I_L(\calE)=V_0-V_\calE$. Thus $\Xi_K(\Y)=\mathcal I_L(\calE)-\mathcal I_L(\calF)$. More locally, \eqref{eq:condreg} gives
\begin{equation}\label{supp-eq:localregret}
 \frac{d\Xi_K}{dQ_Y}(y)=\min_a\EE_J[m_a(X)\mid Y=y]-\EE_J[\min_a m_a(X)\mid Y=y].
\end{equation}
For any reported-data Bayes rule $\delta_Y^*$ and measurable report region $C$, this also equals in integrated form $\Xi_K(C)=\EE_J[\one_{\{Y\in C\}}r_{\delta_Y^*(Y)}(X)]$. This is a conditional regret representation of the feature gap studied by \citet{vanrooyenwilliamson2015}. For finite parameter spaces, writing $H_L(p)=\min_a\sum_i p_iL(i,a)$ for the concave Bayes entropy and $\Pi_X,\Pi_Y$ for the posterior probability vectors, the right side of \eqref{supp-eq:localregret} is $H_L(\Pi_Y(y))-\EE[H_L(\Pi_X(X))\mid Y=y]$. The identity does not require finite parameter spaces when expressed using conditional loss vectors. Equation~\eqref{eq:actualregret} explains why this representation identifies the sources for a fixed Bayes rule, whereas the lifted matching problem also describes simultaneous contributions from its alternatives.

\subsection{Support functions and multidistribution divergences}
For finite parameter spaces with prior weights $\pi_i$, let
\[D_L=\operatorname{conv}\{(-\pi_iL(i,a))_{i=1}^n:a\in\Ac\}.\] If $p=(dP_i/d\rho)_i$ for a common dominating finite measure $\rho$, the support function satisfies $\sigma_{D_L}(p)=-\min_a d\nu_a/d\rho$. Defining the support-function integral $I_{D_L}(\calE)=\int\sigma_{D_L}(p)d\rho$ gives $V_\calE=-I_{D_L}(\calE)$ and $\Xi_K(\Y)=I_{D_L}(\calE)-I_{D_L}(\calF)$. This is the connection to the geometry of \citet{williamsoncranko2024}, with the prior absorbed into the loss vectors.

The same identity has a multidistribution divergence representation \citep{duchietal2018}. Suppose initially $P_i\ll P_n$ for all $i$ and define the convex function on $\mathbb R_+^{n-1}$
\[
 f(t)=V_0-\min_a\left\{\sum_{i<n}\pi_iL(i,a)t_i+\pi_nL(n,a)\right\}.
\]
Since $f(\one)=0$, integrating $f((dP_i/dP_n)_{i<n})$ against $P_n$ gives the decision-induced divergence $D_f(\calE)=V_0-V_\calE$. In particular $\Xi_K(\Y)=D_f(\calE)-D_f(\calF)$. To include singular components, the homogeneous perspective at $p_n=0$ is defined by continuity: for all $p\geq0$ it is $V_0p_n-\min_a\sum_i\pi_i L(i,a)p_i$. Integration against a common dominating measure then yields the same identity without the domination assumption. Neither this divergence contraction nor \eqref{supp-eq:localregret} is a new statistical information identity. The matching representation adds the joint source structure to these descriptions.

\subsection{Likelihood-ratio geometry and deficiency}
The measure-valued representation of information
loss can also be connected to the classical
likelihood-ratio geometry of statistical
experiments. Under data processing, likelihood-ratio
vectors are averaged conditionally, and the
resulting concavity gap coincides with the
density of newly matched residual loss mass.

To make this connection precise, suppose
$\Theta=\{1,\ldots,n\}$ and the prior weights
$\pi_i$ are positive. Let
$S_\calE=\sum_{i=1}^n P_i$ and define the
normalized likelihood-ratio vector
\[
U(x)=
\left(
\frac{dP_1}{dS_\calE}(x),\ldots,
\frac{dP_n}{dS_\calE}(x)
\right),
\]
which lies in the probability simplex.
The distribution of $U$ under $S_\calE$
is a finite-mass version of Blackwell's
canonical measure. Define the concave,
piecewise-affine function
\(\displaystyle
h(u)=
\min_{a\in\Ac}
\sum_{i=1}^n\pi_iL(i,a)u_i.
\)
Then the minimum Bayes risk can be written
\(\displaystyle
V_\calE=\int_\X h(U(x))\,S_\calE(dx).
\)
Under garbling, the processed likelihood-ratio
vector satisfies
\(
U_Y(Y)=\EE[U(X)\mid Y]
\)
under the joint law obtained by combining
$S_\calE/n$ with $K$. The posterior
martingale description in Blackwell's
Theorems~4 and~6 and the likelihood-ratio
approach of \citet[Section~2.3]{lecamyang2000}
are therefore directly applicable.

The measure-valued matching identity identifies
the conditional concavity gap at each reported
observation. With $S_\calF=S_\calE K$,
\begin{equation}\label{supp-eq:jensen}
\frac{d\Xi_K}{dS_\calF}(y)
=
h(U_Y(y))
-
\EE[h(U(X))\mid Y=y],
\; S_\calF\text{-a.e.}
\end{equation}
Indeed, the two terms on the right-hand side
are the densities of
$\bigwedge_{a\in\Ac}(\nu_a K)$ and
$\gamma^*K$ with respect to $S_\calF$,
respectively. The right-hand side is
nonnegative by conditional Jensen's inequality. Its integral
is the increase in minimum Bayes risk,
while the left-hand side identifies the
same increase as newly matched residual
loss mass. Thus, \eqref{supp-eq:jensen} connects
the likelihood-ratio and partial-matching
descriptions of information loss, rather
than establishing a new convex-order
result. In the binary zero--one-loss case,
with $\Theta=\{0,1\}$, the greatest
common mass before processing is
\[
\pi_1(P_1\wedge\lambda P_0)(\X),
\qquad \lambda=\pi_0/\pi_1,
\]
recovering the matching profile of
\citet{tabri2026np} as a special case.

Le Cam's deficiency \citep{LeCam1964} extends the comparison
from a fixed Bayesian decision problem to
a uniform assessment of how well one
experiment can approximate another.
Rather than fixing a prior and loss
function, it considers reconstruction
of the original sampling distributions
uniformly across parameter values.
For finite parameter and observation
spaces, adopt the total-variation convention
\[
\|P-Q\|_{\TV}
=
\sup_B|P(B)-Q(B)|
\]
and define the directed deficiency from
$\calF$ to $\calE$ by
\[
\delta(\calF,\calE)
=
\inf_T\max_i\|Q_iT-P_i\|_{\TV},
\]
where $Q_i=P_iK$ and $T$ ranges over
Markov kernels that attempt to reconstruct
an $\calE$-observation from an
$\calF$-observation.

For $\calF=\calE K$, the finite-experiment
randomization criterion gives
\begin{equation}\label{supp-eq:deficiency}
\delta(\calF,\calE)
=
\sup_{\Pi,L,\Ac}
\bigl(V_\calF-V_\calE\bigr)
=
\sup_{\Pi,L,\Ac}
\Xi_K^{\Pi,L}(\Y),
\end{equation}
where the supremum is over finite action
sets, priors, and loss functions satisfying
$0\leq L\leq1$. Here
$\Xi_K^{\Pi,L}$ emphasizes the dependence
of the residual-matching measure on the
specified prior and loss function.
Thus, deficiency is the largest increase
in minimum Bayes risk, or equivalently
the largest additional residual matching,
over bounded Bayesian decision problems. This is the classical randomization
characterization of deficiency
\citep[Theorems~6.3.4 and~6.4.1]
{torgersen1991}, expressed through
the partial-matching identity.

In particular, for finite experiments,
$\Xi_K^{\Pi,L}=0$ for every bounded
Bayesian decision problem if and only if
$\delta(\calF,\calE)=0$. By the
randomization criterion~
\citep[Theorem~6.4.1]{torgersen1991},
the latter is equivalent to the existence
of a Markov kernel
$H:\Y\rightsquigarrow\X$ satisfying
\[
P_i=(P_iK)H
\qquad\text{for every }i.
\]
Since $\calF=\calE K$, this establishes
Blackwell equivalence of the two
experiments. Thus, preservation of
minimum Bayes risk across all bounded
decision problems characterizes
sufficiency of $K$ for the experiment
$\calE$, whereas
Proposition~\ref{prop:preserve}
characterizes preservation for a
fixed decision problem.

The illustration in Appendix~\ref{supp-sec:example}
shows why the maximization in
\eqref{supp-eq:deficiency} matters. For the
displayed loss matrix and uniform prior,
complete pooling raises minimum Bayes
risk by $1/3$. However, the reverse
deficiency of $\calF_2$ relative to
the perfectly revealing experiment
$\calE$ is $2/3$.
Indeed, a reconstruction kernel applied
to the constant report $y$ chooses
the original observation $x_j$ with
probability $t_j$, where $t_j\geq0$
and $\sum_jt_j=1$. Its total-variation
error in state $i$ is $1-t_i$, and hence
\[
\begin{aligned}
\delta(\calF_2,\calE)
&=
\min_{\substack{t_j\geq0\\
                \sum_jt_j=1}}
\max_i(1-t_i)=\tfrac23.
\end{aligned}
\]
The larger risk gap is attained, for
example, with the same uniform prior
but the state-identification loss
\[
L_{\mathrm{id}}(i,a)=\one\{i\neq a\}.
\]
Perfect observation gives zero Bayes
risk, whereas the constant report
gives $2/3$. Thus, $\Xi_K$ quantifies
information loss for a specified
Bayesian decision problem, while
deficiency takes the largest such
loss over bounded decision problems.

There is also an optimal-transport
interpretation of deficiency. For the
discrete metric
$d_0(x,x')=\one\{x\neq x'\}$,
the Wasserstein-1 distance coincides
with total variation:
\[
W_{1,d_0}(P,Q)
=
1-(P\wedge Q)(\X)
=
\|P-Q\|_{\TV}.
\]
Consequently,
\[
\delta(\calF,\calE)
=
\inf_T\max_i
W_{1,d_0}(Q_iT,P_i).
\]
Equivalently, the maximal-coupling
identity gives
\[
\delta(\calF,\calE)
=
1-\sup_T\min_i
(P_i\wedge Q_iT)(\X).
\]
Thus, deficiency admits a minimax
optimal-transport interpretation:
it is the complement of the greatest
worst-case common mass attainable
through a reconstruction kernel
shared across parameter values.
This differs from the partial-matching
formulation of $\Xi_K$, which concerns
the action-specific residual loss
measures of a fixed Bayesian decision
problem. Both interpretations,
however, express statistical information
through the mass that can be matched
under the relevant constraints.

\section{The acquisition of additional demand information}
\label{supp-app:newsacquisition}
Does the distinction in \eqref{eq:newsprofiles} matter for acquiring information? Suppose that, before receiving the report $Y$, the retailer can choose to acquire at most one of two additional sources of information about the original forecast. The first provides a binary report $Z_L$ intended to indicate whether $X=L$, whereas the second provides a binary report $Z_H$ intended to indicate whether $X=H$.

Neither binary report is perfectly accurate. For simplicity, assume that the probabilities of a false positive and a false negative are equal for each report. More precisely, for $i\in\{L,H\}$,
\[
 \Pr(Z_i=1\mid X=i)
 =
 \Pr(Z_i=0\mid X=x)
 =p_i,\qquad x\neq i.
\]
Assume also that, conditional on the original forecast $X$, each additional report is independent of $(D,Y)$. The accuracies of the two reports are $p_L=.85$ and $p_H=.90$, respectively.

Acquiring either report entails a fixed cost, irrespective of the inventory quantity subsequently selected or realized demand. The acquisition costs are $.05$ for $Z_L$ and $.09$ for $Z_H$. After receiving the available reports, the retailer chooses an optimal inventory quantity. The retailer must therefore assess whether the reduction in minimum expected inventory cost from acquiring additional information justifies its acquisition cost.

Under $K_A$, the low indicator distinguishes the two forecasts giving the ambiguous report. Their opposing residual capacities at threshold 0 are $.7/3$ and $.8/3$. Splitting these capacities between the two indicator outcomes gives the remaining information loss
\begin{equation}\label{supp-eq:newsindicator}
 \frac{1}{3}\{\min(.7p,.8(1-p))+\min(.7(1-p),.8p)\}.
\end{equation}
For $p\geq 8/15$ this is $(1-p)/2$. The high indicator does not distinguish the pooled forecasts and has no value under $K_A$. The analogous calculation under $K_B$ reverses the roles of the two indicators. Table~\ref{supp-tab:newsacquisition} reports their net values, i.e., the reduction in minimum expected inventory cost minus the acquisition cost.
\begin{table}[htbp]
\centering\small
\caption{Net value of acquiring additional forecast information.}\label{supp-tab:newsacquisition}
\begin{tabular}{lrrrr}
\hline
Indicator & Accuracy & Cost & Under $K_A$ & Under $K_B$\\\hline
Low & .85 & .05 & $\mathbf{.10833}$ & $-.05000$\\
High & .90 & .09 & $-.09000$ & $\mathbf{.09333}$\\
None & -- & 0 & 0 & 0\\\hline
\end{tabular}
\end{table}
The optimal acquisition decision differs between the mechanisms: the retailer buys the less accurate low indicator under $K_A$, and the more accurate high indicator under $K_B$. Recomputing posterior expected costs would give the same result. The residual representation explains it by identifying which opposing contributions remain compatible with the same report and which new signal separates them.

\section{Detailed proof of Proposition~\ref{prop:allplans}}\label{supp-sup:allplans}
\begin{proof}
I first establish that each $\mathcal C_a$ is nonempty. By Theorem~\ref{thm:main}, the maximal partial matching problem \eqref{eq:lift} admits an optimal plan $\Lambda^*$. Because $\Lambda^*$ is feasible, its $(x_a,y)$-marginal satisfies $\Lambda^*_{aY}\leq S_a$ for every $a\in\Ac$. Moreover, as established in the discussion following the proof of Theorem~\ref{thm:main}, the $\Y$-marginal of every optimal plan is $\Xi_K$. Because the $\Y$-marginal of $\Lambda^*_{aY}$ is also the $\Y$-marginal of $\Lambda^*$, it follows that
\(
 (\Lambda^*_{aY})_Y=\Lambda_Y^*=\Xi_K.
\)
Thus, $\Lambda^*_{aY}$ satisfies both conditions in \eqref{eq:Ca}, establishing that $\mathcal C_a$ is nonempty for every $a\in\Ac$.

The same argument applies to every optimal plan $\Lambda^*\in\mathcal O_K$. In particular, writing $M_a=\Lambda^*_{aY}$ for each $a\in\Ac$, we have $(M_a)_a\in\prod_a\mathcal C_a$ and, by the definition of $\mathcal G(M_1,\ldots,M_k)$, $\Lambda^*\in\mathcal G(M_1,\ldots,M_k)$. Hence,
\(
 \mathcal O_K\subseteq
 \bigcup_{(M_a)_a\in\prod_a\mathcal C_a}
 \mathcal G(M_1,\ldots,M_k).
\)

I next establish that every collection $(M_a)_a\in\prod_a\mathcal C_a$ admits a joint measure with the prescribed marginals. If $\Xi_K$ is the zero measure, then each $M_a$ is a nonnegative measure with zero total mass and is therefore also the zero measure. In this case, the zero measure on $\X^k\times\Y$ has the prescribed marginals. Suppose henceforth that $\Xi_K$ is nonzero.

By \eqref{eq:Ca}, the measures $M_1,\ldots,M_k$ have a common $\Y$-marginal, namely $\Xi_K$. Because $\X$ and $\Y$ are standard Borel spaces, each $M_a$ admits a disintegration with respect to $\Xi_K$. That is, for each $a\in\Ac$, there exists a probability kernel $H_a^M$ from $\Y$ to $\X$ such that
\(
 M_a(dx,dy)=H_a^M(dx\mid y)\Xi_K(dy).
\)
The kernel $H_a^M$ describes how the mass of $M_a$ associated with a reported observation $y$ is distributed over the original observations.

Using these kernels, define a finite nonnegative measure $\Lambda^M$ on $\X^k\times\Y$ by
\[
 \Lambda^M(dx_1,\ldots,dx_k,dy)
 =\Xi_K(dy)\prod_{a\in\Ac}H_a^M(dx_a\mid y).
\]
To verify that $\Lambda^M$ has marginals given by the measures $M_1,\ldots,M_k$, consider its $(x_a,y)$-marginal for an arbitrary action $a\in\Ac$. For measurable sets $B\subseteq\X$ and $C\subseteq\Y$, integrating out the original observations associated with the other actions gives
\begin{align*}
 \Lambda^M_{aY}(B\times C)
 &=\int_C H_a^M(B\mid y)
   \prod_{\substack{b\in\Ac\\b\neq a}}
   H_b^M(\X\mid y)\,\Xi_K(dy)\\
 &=\int_C H_a^M(B\mid y)\,\Xi_K(dy)=M_a(B\times C),
\end{align*}
where the second equality follows because each $H_b^M(\cdot\mid y)$ is a probability measure and the third follows from the disintegration of $M_a$. Because the two finite measures agree on all measurable rectangles, they agree on the product sigma-algebra. Hence, $\Lambda^M_{aY}=M_a$ for every $a\in\Ac$. This establishes that $\Lambda^M\in\mathcal G(M_1,\ldots,M_k)$ and, in particular, that $\mathcal G(M_1,\ldots,M_k)$ is nonempty.

It remains to establish the reverse inclusion in \eqref{eq:allplans}. Let $(M_a)_a\in\prod_a\mathcal C_a$ and consider any joint measure $\Lambda\in\mathcal G(M_1,\ldots,M_k)$. By the definition of $\mathcal G(M_1,\ldots,M_k)$ and \eqref{eq:Ca},
\(
 \Lambda_{aY}=M_a\leq S_a
 \;\text{for every }a\in\Ac.
\)
Thus, $\Lambda$ is a feasible partial transport plan for \eqref{eq:lift}. Moreover, its $\Y$-marginal satisfies
\(
 \Lambda_Y=(\Lambda_{aY})_Y=(M_a)_Y=\Xi_K.
\)
Consequently, the total mass of $\Lambda$ is
\(
 \Lambda(\X^k\times\Y)
 =\Lambda_Y(\Y)
 =\Xi_K(\Y).
\)
By \eqref{eq:mainvalue}, $\Xi_K(\Y)$ is the optimal value of \eqref{eq:lift}. Hence, $\Lambda$ is optimal. Because this argument applies to every joint measure with marginals given by any collection $(M_a)_a\in\prod_a\mathcal C_a$, including the case where $\Xi_K$ is the zero measure, we obtain
\(
 \bigcup_{(M_a)_a\in\prod_a\mathcal C_a}
 \mathcal G(M_1,\ldots,M_k)
 \subseteq\mathcal O_K.
\)
Combining the two inclusions establishes \eqref{eq:allplans}.
\end{proof}

\section{Proof of Theorem~\ref{thm:refinement}}
\label{supp-sup:thm:refinement}

\begin{proof}
I first establish \eqref{eq:recoverbound}
and then construct an optimal plan that attains
the bound simultaneously for all measurable
$C\subseteq\Y$.

Consider an arbitrary optimal plan
$\Lambda\in\mathcal O_K$. By
Theorem~\ref{thm:main} and the definition
of $\mathcal O_K$, its report marginal is
$\Xi_K$. Thus, for every measurable
$C\subseteq\Y$,
\begin{align*}
 \Xi_K(C)
 &=\Lambda(\X^k\times C)\\
 &=\Lambda(A_T\cap(\X^k\times C))
   +\Lambda(A_T^c\cap(\X^k\times C)).
\end{align*}
The first term records the mass of the matches
that remain compatible with a common augmented
report after retaining $T$, and the second
records the mass of those that do not. To bound
the second term from below, I first bound the
first term from above.

Restrict $\Lambda$ to $A_T$ and map the
restricted measure to $\X^k\times(\Y\times\Z)$
by sending
\[
 (x_1,\ldots,x_k,y)\longmapsto
 (x_1,\ldots,x_k,y,T(x_1)).
\]
Denote the resulting measure by
$\widetilde\Lambda$. Because the restricted
measure is concentrated on $A_T$, the augmented
report is $(y,T(x_a))$ for every action $a$.
Let $\widetilde\Lambda_{aYZ}$ denote the
$(x_a,y,z)$-marginal of $\widetilde\Lambda$.
For any measurable
$B\subseteq\X\times\Y\times\Z$,
\begin{align*}
 \widetilde\Lambda_{aYZ}(B)
 &=\int_{A_T}
   \one_B(x_a,y,T(x_a))\,d\Lambda\\
 &\leq\int_{\X\times\Y}
   \one_B(x,y,T(x))\,d\Lambda_{aY}(x,y)\\
 &\leq\int_{\X\times\Y}
   \one_B(x,y,T(x))\,dS_a(x,y).
\end{align*}
The last inequality follows from
$\Lambda_{aY}\leq S_a$. Since
$S_a(dx,dy)=R_a(dx)K(dy\mid x)$, the last
integral is the mass assigned to $B$ by
$R_a(dx)K^T(dy,dz\mid x)$. Thus
$\widetilde\Lambda$ satisfies all the marginal
domination restrictions of the lifted
partial-matching problem under $K^T$.

By the argument in the proof of
Theorem~\ref{thm:main}, the augmented-report
marginal of any feasible plan under $K^T$ is
dominated by $\Xi_{K^T}$. Projecting this
inequality onto $\Y$ yields
\[
 \Lambda(A_T\cap(\X^k\times C))
 \leq\eta_T(C)
\]
for every measurable $C\subseteq\Y$. Hence,
\begin{align*}
 &\Lambda(A_T^c\cap(\X^k\times C))\\
 &\qquad=\Xi_K(C)
 -\Lambda(A_T\cap(\X^k\times C))\\
 &\qquad\geq\Xi_K(C)-\eta_T(C)
 =G_T(C).
\end{align*}
Since $\Lambda$ was arbitrary, this establishes
\eqref{eq:recoverbound}.

To establish that this bound is attainable,
I reverse the preceding construction. Rather
than starting with an optimal plan under $K$
and retaining the matches compatible with $T$,
I start with an optimal plan under $K^T$ and
ask whether it can be completed to an optimal
plan under $K$ without removing any of its
matches.

By Theorem~\ref{thm:main}, there exists an
optimal lifted plan for $K^T$ with
augmented-report marginal $\Xi_{K^T}$.
Its $(x_a,y,z)$-marginal is dominated by
$R_a(dx)K^T(dy,dz\mid x)$ for each $a$.
The latter measure is concentrated on
$z=T(x)$ by the definition of $K^T$.
Consequently, the original observations in
each match have the same value of $T$, up
to a null set of the plan.

Dropping $z$ therefore gives a measure
$\Lambda^0$ on $\X^k\times\Y$ concentrated
on $A_T$. Its action--report marginals
satisfy $\Lambda^0_{aY}\leq S_a$, because
projecting $R_a(dx)K^T(dy,dz\mid x)$ onto
$\X\times\Y$ gives $S_a$. Its report marginal
is $\Lambda^0_Y=\eta_T$. In particular,
\[
 \Lambda^0(A_T\cap(\X^k\times C))
 =\eta_T(C)
\]
for every measurable $C\subseteq\Y$.

It remains to show that the residual mass not
yet used by $\Lambda^0$ is sufficient to
complete the matching under $K$. For each
action $a$, define the unused residual measure
\[
 U_a=S_a-\Lambda^0_{aY}.
\]
This is a finite nonnegative measure because
$\Lambda^0_{aY}\leq S_a$. Since taking
marginals preserves differences of these
finite measures, its report marginal is
\[
 (U_a)_Y=R_aK-\eta_T.
\]

Recall that $\Xi_K\leq R_aK$ for every $a$.
Subtracting $\eta_T$ from both sides gives
\[
 G_T=\Xi_K-\eta_T\leq (U_a)_Y,
 \qquad a\in\Ac.
\]
Thus the additional mass required to make
the report marginal equal to $\Xi_K$ is
available from every action-specific unused
residual measure.

Disintegrate each $U_a$ with respect to its
report marginal:
\[
 U_a(dx,dy)=H_a^U(dx\mid y)(U_a)_Y(dy),
\]
where $H_a^U$ is a probability kernel (which
may be chosen arbitrarily if $U_a=0$).
Define an additional matching measure by
\[
 \Lambda^1(dx_1,\ldots,dx_k,dy)
 =G_T(dy)\prod_{a\in\Ac}H_a^U(dx_a\mid y).
\]
Integrating out the other original observations
gives its action--report marginal
\begin{align*}
 \Lambda^1_{aY}(dx,dy)
 &=H_a^U(dx\mid y)G_T(dy)\\
 &\leq H_a^U(dx\mid y)(U_a)_Y(dy)\\
 &=U_a(dx,dy),
\end{align*}
where the inequality follows from
$G_T\leq (U_a)_Y$. Moreover, integrating out
all the original observations gives
$\Lambda^1_Y=G_T$.

Now consider the completed plan
$\Lambda^T=\Lambda^0+\Lambda^1$. Its
action--report marginals satisfy
\[
 \Lambda^T_{aY}
 \leq\Lambda^0_{aY}+U_a=S_a
 \qquad\text{for every }a\in\Ac,
\]
so it is feasible under $K$. Its report
marginal is
\[
 \Lambda_Y^T=\eta_T+G_T=\Xi_K.
\]
Therefore $\Lambda^T$ is optimal under $K$
by Theorem~\ref{thm:main}.

Finally, because $\Lambda^0$ is concentrated
on $A_T$ and $\Lambda^T$ contains $\Lambda^0$,
for every measurable $C\subseteq\Y$,
\begin{align*}
 \Lambda^T(A_T\cap(\X^k\times C))
 &\geq\Lambda^0(A_T\cap(\X^k\times C))\\
 &=\eta_T(C).
\end{align*}
The first part of the proof establishes the
reverse inequality for every optimal plan
under $K$, including $\Lambda^T$. Thus
equality holds.

In particular, the additional measure
$\Lambda^1$ cannot assign positive mass to
$A_T$: otherwise the mass matched compatibly
with $T$ would exceed the maximum attainable
under $K^T$. Using $\Lambda_Y^T=\Xi_K$ gives
\[
 \Lambda^T(A_T^c\cap(\X^k\times C))
 =\Xi_K(C)-\eta_T(C)=G_T(C).
\]
This establishes simultaneous attainment in
\eqref{eq:recoverbound}. Taking $C=\Y$
yields \eqref{eq:recover} and the
equivalent maximal compatible-mass
representation.
\end{proof}

\subsection{A numerical illustration of
Theorem~\ref{thm:refinement}}
\label{supp-sup:example:refinement}

To illustrate why the reduction in minimum Bayes
risk is characterized by a minimum over optimal
matching plans, consider a classification problem
with two equally probable states and zero--one
loss. The original observation $X$ takes four
possible values $x_{it}$, where $i\in\{1,2\}$
identifies the true state and $t\in\{0,1\}$
identifies the value of an additional statistic
$T$, so that $T(x_{it})=t$. Suppose that the prior
predictive distribution assigns probabilities
\[
\begin{array}{c|cc}
 & t=0 & t=1\\
\hline
i=1 & .15 & .35\\
i=2 & .35 & .15
\end{array}
\]
to the four original observations.

Because the original observation identifies the
true state, the minimum Bayes risk under the
original experiment is zero. Consequently, the
residual loss associated with action $a$ is one
at observations identifying the other state and
zero elsewhere.

Suppose that the reporting mechanism $K$ maps
all four original observations to a common report
$y$. The decision-maker therefore cannot
distinguish between any of the original
observations. Table~\ref{supp-tab:refinement-capacities}
presents the residual mass associated with each
action, distinguishing between original
observations according to their values of $T$.

\begin{table}[htbp]
\centering
\caption{Available residual mass associated with
each action and value of the additional
statistic.}
\label{supp-tab:refinement-capacities}
\begin{tabular}{lccc}
\hline
 & $T=0$ & $T=1$ & Total\\
\hline
Action 1 & .35 & .15 & .50\\
Action 2 & .15 & .35 & .50\\
\hline
\end{tabular}
\end{table}

Before retaining $T$, the entire residual mass
associated with each action can be matched at
the common report. Hence,
\[
 \Xi_K(\{y\})=\min\{.50,.50\}=.50.
\]
Now suppose that the additional statistic $T$
is retained alongside $Y$. Residual mass
originating from observations with different
values of $T$ can no longer be matched at a
common augmented report. The common residual
mass associated with each value of $T$ is
therefore
\[
 \Xi_{K^T}(\{(y,0)\})=\min\{.35,.15\}=.15
\]
and
\[
 \Xi_{K^T}(\{(y,1)\})=\min\{.15,.35\}=.15.
\]
It follows that
\[
 \Xi_{K^T}(\Y\times\Z)=.30.
\]
Thus, the reduction in minimum Bayes risk
obtained by retaining $T$ is
\[
 V_{\calE K}-V_{\calE K^T}=.50-.30=.20.
\]

Can this reduction be recovered by examining
which original observations are distinguished
by $T$ in an optimal matching plan under $K$?
To answer this question, consider the two
matching plans presented in
Table~\ref{supp-tab:refinement-plans}. Each entry
records the amount of residual mass jointly
matched from original observations having the
indicated values of $T$ for actions 1 and 2.

\begin{table}[htbp]
\centering
\caption{Two optimal matching plans under $K$.
The diagonal entries represent matches that
remain feasible after retaining $T$, whereas
the off-diagonal entries represent matches
that are no longer feasible.}
\label{supp-tab:refinement-plans}
\begin{tabular}{c|cc|cc}
\hline
 & \multicolumn{2}{c|}{Plan $\Lambda^{(A)}$}
 & \multicolumn{2}{c}{Plan $\Lambda^{(B)}$}\\
\cline{2-5}
 & \multicolumn{2}{c|}{Action 2}
 & \multicolumn{2}{c}{Action 2}\\
Action 1
 & $T=0$ & $T=1$
 & $T=0$ & $T=1$\\
\hline
$T=0$ & 0 & .35 & .15 & .20\\
$T=1$ & .15 & 0 & 0 & .15\\
\hline
Total matched mass
 & \multicolumn{2}{c|}{.50}
 & \multicolumn{2}{c}{.50}\\
\hline
\end{tabular}
\end{table}

Notice that both plans satisfy the marginal
domination restrictions implied by the
available residual masses in
Table~\ref{supp-tab:refinement-capacities}.
Furthermore, each plan matches residual mass
of .50, and is therefore optimal under $K$.

Under plan $\Lambda^{(A)}$, all residual mass
is matched between original observations
having different values of $T$. Hence,
\[
 \Lambda^{(A)}(A_T)=0,
 \qquad
 \Lambda^{(A)}(A_T^c)=.50.
\]
Retaining $T$ makes all the matches in this
particular plan infeasible. However, this
does not mean that retaining $T$ eliminates
all the unavoidable residual loss.

To see why, consider plan $\Lambda^{(B)}$.
This plan matches .15 units of residual mass
between original observations with $T=0$
and another .15 units between original
observations with $T=1$. These matches
remain feasible after retaining $T$.
Consequently,
\[
 \Lambda^{(B)}(A_T)=.30,
 \qquad
 \Lambda^{(B)}(A_T^c)=.20.
\]
Thus, although retaining $T$ makes all the
matches in plan $\Lambda^{(A)}$ infeasible,
it remains possible to match .30 units of
residual mass using alternative combinations
of original observations that are not
distinguished by $T$.

Moreover, no optimal matching plan under $K$
can match more than .15 units of residual
mass between original observations with
$T=0$, because only .15 units are available
from action 2 in this region. Similarly,
no optimal plan can match more than .15 units
between original observations with $T=1$,
because only .15 units are available from
action 1 in this region. Hence, for every
$\Lambda\in\mathcal O_K$,
\[
 \Lambda(A_T)\leq .30.
\]
Since every optimal plan matches residual
mass of .50, it follows that
\[
 \Lambda(A_T^c)\geq .50-.30=.20.
\]
Plan $\Lambda^{(B)}$ attains this lower
bound. Consequently,
\[
 \min_{\Lambda\in\mathcal O_K}
 \Lambda(A_T^c)
 =.20
 =V_{\calE K}-V_{\calE K^T},
\]
as established more generally in
Theorem~\ref{thm:refinement}.

The distinction between the two plans
illustrates the importance of accounting for
the nonuniqueness of optimal matching plans
when assessing the informational value of an
additional statistic. The amount of residual
mass separated by the statistic in a
particular optimal plan may overstate the
information recovered, because some of those
matches can be replaced by matches that
remain feasible under the augmented
reporting mechanism. The information
recovered corresponds precisely to the
amount of matched residual mass for which
no such replacement is possible.

\end{document}